\documentclass[10pt,reqno]{amsart}
\usepackage[nodisplayskipstretch]{setspace}
\usepackage[brazilian,english]{babel} 
\usepackage[T1]{fontenc}
\usepackage{amsfonts,amsthm,amssymb,amsmath,mathrsfs}  
\usepackage{graphicx,color}       
\usepackage{latexsym}       
\usepackage{overpic}        
\usepackage[colorlinks=false, linktocpage=true]{hyperref}
\usepackage{graphicx}
\usepackage{multicol}
\usepackage{color}
\usepackage{comment}
\usepackage{multirow} 
\usepackage{mathtools}
\usepackage{xcolor}
\usepackage{tikz}
\usetikzlibrary{patterns, positioning}
\mathtoolsset{showonlyrefs}

\newtheorem{theorem}{Theorem}[section]
\newtheorem{corollary}[theorem]{Corollary}

\newtheorem{lemma}[theorem]{Lemma}

\newtheorem{proposition}[theorem]{Proposition}

\theoremstyle{definition}
\newtheorem{definition}[theorem]{Definition}
\newtheorem{remark}[theorem]{Remark}

\newcommand{\ep}{\varepsilon}

\newcommand{\ER}{\mathcal E_R}
\newcommand{\abs}[1]{\left|#1\right|}
\newcommand{\norm}[2]{\left\|#1\right\|_{#2}}
\newcommand{\normp}[1]{\left\|#1\right\|_{\dot{H}^2}}

\newcommand{\R}{\mathbb{R}}
\newcommand{\N}{\mathbb{N}}
\newcommand{\C}{\mathbb{C}}

\newcommand{\Z}{\mathbb{Z}}

\newcommand{\HR}{\dot{H}^{2}(\R^{6})}
\newcommand{\HRR}{\dot{H}^{2}(\R^{6},\R)}
\newcommand{\HRC}{\dot{H}^{2}(\R^{6},\C)}

\usepackage{a4wide}
\usepackage{mathabx}

\newcommand{\Lc}{\mathcal{L}}
\newcommand{\Yc}{\mathcal{Y}}
\newcommand{\Sc}{\mathcal{S}}
\newcommand{\RE}{\mathrm{Re}}

\newcommand{\h}{\|_{\dot{H}^2}}

\newcommand{\pl}{\langle}
\newcommand{\pr}{\rangle}

\numberwithin{equation}{section}

\begin{document}
	\title[]{Threshold solutions for energy critical biharmonic Schrödinger equation in six dimensions}

	\author[L. Campos]{Luccas Campos}
	\author[L. G. Farah]{Luiz Gustavo Farah}
	\author[M. Hespanha]{Maicon Hespanha}
	\author[R. Scarpelli]{Renzo Scarpelli}
    	\address{ICEx, Universidade Federal de Minas Gerais, Av. Antônio Carlos, 6627, Caixa Postal 702, 30123-970 Belo Horizonte, MG, Brazil}
	\email{luccas@ufmg.br}
    \email{farah@mat.ufmg.br}
	\email{mshespanha@gmail.com}
	\email{renzoscb123@gmail.com}


\begin{abstract}
We classify the radial threshold solutions for the focusing energy-critical biharmonic nonlinear Schr\"odinger equation in six dimensions. The main new ingredients in our analysis are a spectral study of the linearized operator based on the conformal invariance of the bi-Laplacian and a localized virial argument above the ground state that relies on the conservation of mass instead of the positivity of the variance.
\end{abstract}
	
	\maketitle

\section{Introduction}

We consider the focusing, energy-critical biharmonic nonlinear Schr\"odinger equation (BNLS) in six space dimensions
\begin{equation}\label{BNLS}
\begin{cases}
i\partial_t u-\Delta^2 u+|u|^4u=0, & (t,x)\in\R\times\R^6,\\
u(0,x)=u_0(x)\in \dot{H}^2.
\end{cases}
\end{equation}
Fourth-order Schr\"odinger equations of the form $i\partial_t u+\Delta^2u+\varepsilon\Delta u+\lambda|u|^{p}u=0$ were introduced by Karpman~\cite{Karpman} and Karpman and Shagalov~\cite{Karpmn2} to describe the effect of small fourth-order dispersion on the propagation of intense laser beams with Kerr nonlinearity and have been studied from the numerical~\cite{FIP} and the analytical~\cite{AKS,Pausader,Pausader2,MXZ,BL17} points of view. Here we are concerned with $\varepsilon=0$.

If $u$ solves~\eqref{BNLS}, then so does $u_\lambda(t,x)=\lambda\,u(\lambda^4t,\lambda x)$ for every $\lambda>0$. This rescaling preserves the $\dot H^2$-norm of the solution and the energy
\begin{equation}\label{energy}
E(u(t))=\frac12\int_{\R^6}|\Delta u(t,x)|^2\,dx-\frac16\int_{\R^6}|u(t,x)|^6\,dx,
\end{equation}
which is conserved along the flow. For this reason, \eqref{BNLS} is called energy-critical. For initial data in $H^2(\R^6)$, the mass $M(u(t))=\|u(t)\|_{L^2}^2$ is also conserved.

Besides scaling, the symmetries relevant for this work are the phase rotations $u\mapsto e^{i\theta_0}u$, the time translations $u(t)\mapsto u(t+t_0)$ and the time reversal $u(t,x)\mapsto\overline{u(-t,x)}$. Equation~\eqref{BNLS} is also invariant under space translations, but, since our analysis is restricted to radial data, this symmetry plays no role here. The Cauchy problem~\eqref{BNLS} is locally well posed in $\dot H^2$, the proof relying on the Strichartz estimates for the linear evolution $e^{-it\Delta^2}$. For more details, we refer the reader to Pausader~\cite{Pausader}.

The stationary equation associated with~\eqref{BNLS} is 
\begin{equation}\label{eliptica}
\Delta^2 Q = Q^5, \quad x\in \R^6.
\end{equation}
This equation has the explicit positive radial solution
\begin{equation}\label{groundstate}
Q(x)=\frac{384^{1/4}}{1+|x|^2},
\end{equation}
which is usually called the {ground state}. Up to translation, scaling and multiplication by a constant, $Q$ is an extremizer of the sharp Sobolev inequality
\begin{equation}\label{GN}
\|f\|_{L^6(\R^6)}\leq C_{Sharp}\,\|\Delta f\|_{L^2(\R^6)},\qquad f\in\HR,
\end{equation}
see Lieb~\cite{Lieb83}.

The Pohozaev identity gives $\|\Delta Q\|_{L^2}^2=\|Q\|_{L^6}^6$, hence $E(Q)=\frac13\|\Delta Q\|_{L^2}^2$. Note that $Q(x)\sim|x|^{-2}$ as $|x|\to\infty$, so that $Q\notin L^2(\R^6)$. This lack of integrability, which is also the case for the ground state of the energy-critical NLS in dimensions three and four, affects several steps of our analysis.

In the classical energy-critical NLS equation, the role of the ground state energy as a threshold goes back to Kenig and Merle~\cite{KM06}. For radial data, in dimensions three, four and five, with $E(u_0)<E(W)$, where $W$ is the ground state, they proved scattering if $\|\nabla u_0\|_{L^2}<\|\nabla W\|_{L^2}$ and finite-time blow-up if $\|\nabla u_0\|_{L^2}>\|\nabla W\|_{L^2}$ and $u_0\in L^2$. In the latter case, the radial assumption can be replaced by the finite-variance condition $|x|u_0\in L^2$. The radial assumption in the scattering part of this result was removed by Killip and Visan~\cite{KV} for $d\geq5$ and by Dodson~\cite{Dodson} for $d=4$. The remaining case $d=3$ has been treated very recently by Su and Zhao~\cite{SZ26}.

For the model \eqref{BNLS} with radial data, the scattering part of this dichotomy is due to Pausader~\cite{Pausader2} and, independently, to Miao, Xu and Zhao~\cite{MXZ}. They proved that solutions with $E(u_0)<E(Q)$ and $\|\Delta u_0\|_{L^2}<\|\Delta Q\|_{L^2}$ are global and scatter in both time directions. 
The blow-up part is more delicate. The classical argument relies on the variance $\int|x|^2|u|^2\,dx$, which for the fourth-order case does not lead to a closed differential inequality. Boulenger and Lenzmann~\cite{BL17} replaced it with a localized virial identity for radial solutions and showed that radial $H^2$ solutions blow up in finite time if $E(u_0)<E(Q)$ and $\|\Delta u_0\|_{L^2}>\|\Delta Q\|_{L^2}$, which includes the case $E(u_0)<0$.

At the threshold $E(u_0)=E(Q)$, new dynamics appear. For instance, the ground state $Q$ itself is a radial global solution that neither scatters nor blows up. For the energy-critical NLS, Duyckaerts and Merle~\cite{DM} described the threshold dynamics of radial solutions in dimensions three, four and five. They constructed two special solutions $W^+$ and $W^-$, both converging to $W$ exponentially fast as $t\to+\infty$ and satisfying $\|\nabla W^-(t)\|_{L^2}<\|\nabla W\|_{L^2}<\|\nabla W^+(t)\|_{L^2}$ for all $t$ in their interval of existence. Moreover, they obtained a complete classification of radial threshold solutions, up to the symmetries of the equation. The results of~\cite{DM} have since been extended to several related problems. Li and Zhang~\cite{LZ09} treated the energy-critical NLS in dimensions $d\geq6$, Duyckaerts and Merle~\cite{DMwave} the energy-critical wave equation, Duyckaerts and Roudenko~\cite{DR10} the cubic NLS in three dimensions, and Campos, Farah and Roudenko~\cite{CFR} the intercritical NLS. The case of the inverse-square potential was considered by Yang, Zeng and Zhang~\cite{CRITICAL} and Baker, Campos, Murphy and Scarpelli \cite{baker2026thresholddynamics3dradial} and the inhomogeneous NLS by Liu, Yang and Zhang~\cite{Liu2024arxiv} and by Campos, Farah and Murphy~\cite{CFM26}. More recently, Chen and Wang~\cite{CW26} treated nonradial data below the kinetic threshold in dimension three, and Ma, Miao, Yang, Zhang and Zheng~\cite{MMYZZ26} removed the finite-mass assumption above it for radial data.

Our goal here is to describe the dynamics of threshold solutions for the energy-critical biharmonic Schr\"odinger equation~\eqref{BNLS}. We work only in dimension six, where the nonlinearity is the quintic polynomial $|u|^4u$ and $Q$ has the simple form~\eqref{groundstate}, which makes several computations in the spectral analysis and in the nonlinear estimates explicit. We expect that the methods introduced here can be extended to higher dimensions.

Our first result establishes the existence of two special solutions that converge exponentially to $Q$ in positive time.

\begin{theorem}[Special threshold solutions]\label{T:Orbits}
There are radial $\dot H^2(\R^6)$-solutions $Q^+$ and $Q^-$ of~\eqref{BNLS} , defined at least for $t\geq0$, with $E(Q^\pm)=E(Q)$ and $e_0>0$ such that
\begin{equation}\label{eq:Qpm}
\|Q^\pm(t)-Q\|_{H^2}\leq C e^{-e_0t}\quad\text{for all } t\geq0,
\end{equation}
and 
\begin{equation}\label{eq:Qpm2}
\|Q^-(0)\|_{\dot{H}^2}<\|Q\|_{\dot{H}^2}<\|Q^+(0)\|_{\dot{H}^2}.
\end{equation}
Moreover, $Q^-$ is global and scatters for negative times. 
\end{theorem}

Note that, since $Q\notin L^2(\R^6)$, the solutions $Q^\pm$ do not have finite mass, although $Q^\pm(t)-Q\in L^2(\R^6)$. This is why the estimate in~\eqref{eq:Qpm} holds in the inhomogeneous space $H^2(\R^6)$.

Our second result classifies all radial solutions at the threshold energy.

\begin{theorem}[Classification of radial threshold solutions]\label{T:Classification}
Let $u_0\in\HR$ be radial with $E(u_0)=E(Q)$ and $u(t)$ be the corresponding solution of~\eqref{BNLS}, with maximal interval of existence $I=(T_-,T_+)$.
\begin{enumerate}
\item[(a)] If $\|\Delta u_0\|_{L^2}<\|\Delta Q\|_{L^2}$, then $I=\R$. Moreover, either $u$ scatters in both time directions, or $u=Q^-$ up to the symmetries of the equation.
\item[(b)] If $\|\Delta u_0\|_{L^2}=\|\Delta Q\|_{L^2}$, then $u=Q$ up to the symmetries of the equation.
\item[(c)] If $\|\Delta u_0\|_{L^2}>\|\Delta Q\|_{L^2}$ and $u_0\in L^2(\R^6)$, then $T_->-\infty$ and $T_+<+\infty$; that is, $u$ blows up in finite time in both time directions.
\end{enumerate}
\end{theorem}

Theorem~\ref{T:Classification} gives a dynamical characterization of $Q$ and of the special solutions $Q^\pm$ in the class of radial solutions at the threshold energy, in the spirit of~\cite[Theorem~2]{DM}. Part~(c) corresponds to the case of finite-mass data in~\cite{DM}, but here the alternative $u=Q^+$ does not occur, since $Q^+\notin L^2(\R^6)$. For the energy-critical NLS, the corresponding question for $W^+$ was answered in~\cite[Theorem~1]{DM} for $d=5$, where $W\in L^2$, and only recently in dimensions three and four~\cite{MMYZZ26}, where $W\notin L^2$. In view of these results, we conjecture that, up to the symmetries of the equation, $Q^+$ is the only radial solution with $E(u_0)=E(Q)$ and $\|\Delta u_0\|_{L^2}>\|\Delta Q\|_{L^2}$ that does not blow up in finite time in both time directions.

The radial assumption is needed in the sub-threshold theory of~\cite{Pausader2,MXZ}. It also enters the localized virial estimates, through the virial identity \eqref{eq:virialidentity} of~\cite{BL17} and a radial Sobolev inequality \eqref{eq:radialsob}. On the other hand, the spectral analysis of Section~2 and the construction of the special solutions in Section~3 are carried out without any radial symmetry assumption.

The fourth-order structure of~\eqref{BNLS} requires several new arguments in the implementation of the strategy developed by Duyckaerts and Merle~\cite{DM}. This strategy consists of a spectral analysis of the linearized operator around $Q$, the construction of $Q^\pm$, a modulation analysis near the orbit of $Q$ and the convergence to $Q$ of non-scattering global threshold solutions.

In the spectral analysis, we study the operator $\mathcal L$ obtained by linearizing~\eqref{BNLS} around $Q$. Its kernel and the coercivity properties of the associated quadratic form are obtained via the stereographic projection onto $S^6$, in the spirit of Rey~\cite{Rey}. Under this transformation, $\Delta^2$ becomes the Paneitz operator of the sphere~\cite{Paneitz,Branson}, and the problem reduces to the spectrum of the Laplace--Beltrami operator on $S^6$. The existence of the real eigenvalues $\pm e_0$ of $\mathcal L$ follows the strategy of~\cite{DM,CGNT}, using a truncation of $Q$ as a test function since $Q\notin L^2(\R^6)$.

For the construction of $Q^\pm$, instead of the iterative scheme of approximate solutions used in~\cite{DM}, we rely on the exponential trichotomy for linear Hamiltonian PDEs of Lin and Zeng~\cite{SPECTRAL}, as in the work of Yang, Zeng and Zhang~\cite{CRITICAL}. This provides a decomposition of $\HR$ into unstable, stable and center subspaces, and the solutions $Q^\pm$ are then obtained by a fixed-point argument in Strichartz spaces. The main difficulty lies in the nonlinear estimates, where the slow decay $Q(x)\sim|x|^{-2}$ is compensated by Hardy-type inequalities. The same argument shows that $Q^\pm$ are, up to time translation, the only threshold solutions converging exponentially to $Q$ (see Corollary~\ref{C:SpecialSolutions}).

Below the ground state, we consider threshold solutions as in part~(a) of Theorem~\ref{T:Classification} that do not scatter. The radial profile decomposition of~\cite{MXZ} shows that such solutions are compact modulo scaling, which allows us to rule out finite-time blow-up. We then prove a modulated virial estimate, adapting the approach of~\cite{Liu2024arxiv} to the biharmonic virial identity of~\cite{BL17}. Near the orbit of $Q$, the error terms are controlled using the explicit decay of $Q$ and second-order Hardy inequalities. This yields exponential convergence to $Q$ up to symmetries, and Corollary~\ref{C:SpecialSolutions} then identifies the solution with $Q^-$.

The main new difficulties in our setting appear above the ground state as in part~(c) of Theorem~\ref{T:Classification}. For the energy-critical NLS, the localized virial functional is the time derivative of the localized variance, which is nonnegative, and this yields the positivity of the virial functional for forward global solutions. No such relation is available for~\eqref{BNLS}. Instead, using the conservation of mass as in~\cite{BL17,SH26}, we show that a negative virial functional would satisfy a differential inequality incompatible with forward global existence. This implies the exponential decay of the time integral of $\|\Delta u(t)\|_{L^2}^2-\|\Delta Q\|_{L^2}^2$. A second difficulty is that there is no a priori control of the scaling parameter, which is needed to keep the solution near the orbit of $Q$. We overcome this difficulty using a localized mass estimate, which gives a polynomial bound for the scaling parameter along a sequence of times. The finite-mass assumption is used at each of these steps.

In Section~2 we study the linearized operator around $Q$. Section~3 is devoted to the construction of the special solutions $Q^\pm$ and to their uniqueness. In Section~4 we develop the modulation theory near the orbit of $Q$. In Section~5, we recall the localized virial identity and prove the two virial estimates used in Sections~6 and~7. Sections~6 and~7 contain the convergence results for threshold solutions with kinetic energy below and above that of $Q$, respectively. The proofs of Theorems~\ref{T:Orbits} and~\ref{T:Classification} are completed in Section~8.

	\section{Spectral Analysis} \label{Sec2}
	
	\subsection{The linearized operator}
	We start by noticing that, since $Q$ satisfies \eqref{eliptica}, if we introduce a small perturbation $u(t,x)=Q(x)+v(t,x)$ where $v(t,x)=v_1(t,x)+iv_2(t,x)$ and substitute back in the equation we get
	\begin{equation}\label{eqv}
		i\partial_t v -\Delta^2v+K(v)=iR(v)
	\end{equation}
	where
	\[
	K(v)=(5v_1+iv_2)Q^4\quad \hbox{and}\quad R(v)=iQ^5G(Q^{-1}v),
	\]
	with $G(z)=|1+z|^4(1+z)-1-3z-2\bar{z}$.

Separating the equation \eqref{eqv} into real and imaginary parts, we may define the self-adjoint operators $L_-=\Delta^2-Q^4$ and $L_+=\Delta^2-5Q^4$, and get
\begin{equation}\label{eqvcomplex}
	i\partial_t v_1-\partial_tv_2-L_+v_1-iL_-v_2=iR(v).
\end{equation} 
		
	We may also use the matrix notation for a complex function $v=v_1+iv_2=\begin{bmatrix}
		v_1\\
		v_2\\
	\end{bmatrix}$ and therefore $v$ satisfies the equation
\begin{equation} \label{EQ:Linearized}
    \partial_tv=\mathcal{L}v + R(v)
\end{equation}
	where $\mathcal{L}=JL$ with $J=\displaystyle\begin{bmatrix} 0&I\\ -I&0\\ \end{bmatrix}$ and	$
	{L}=\displaystyle\begin{bmatrix}
		L_+&0\\
		0&L_-\\
	\end{bmatrix}=\begin{bmatrix}
		\Delta^2-5Q^4 &0\\
		0 &\Delta^2-Q^4\\
	\end{bmatrix}. 
	$
	 
	\subsection{Coercivity in $\dot{H}^2$}
	In this section we will use a slight abuse of notation and write
	\[
	\langle L_+f,f\rangle_{L^2}:=\int |\Delta f|^2-5\int Q^4 f^2
	\]
    and
    \[
	\langle L_-f,f\rangle_{L^2}:=\int |\Delta f|^2-\int Q^4 f^2
	\]
	
	One can also see the operator $L:\dot{H}^2\rightarrow\dot{H}^{-2}$ via
	\[
	Lv=L_+v_1+iL_-v_2=\begin{bmatrix}
		L_+v_1\\
		L_-v_2\\
	\end{bmatrix}
	\]
	whose corresponding bilinear form is given by
    \begin{equation}\label{bilinear}
        B(f,g):=\frac{1}{2}\pl L_+f_1,g_1\pr+\frac{1}{2}\pl L_-f_2,g_2\pr.
    \end{equation}
    By a direct calculation, one can easily see that for any $f,g\in\Sc(\R^6)$
			\begin{equation}\label{bilinear2}
				\begin{split}
					B(f,g)=B(g,f),\quad B(\Lc f, g)=-B(f,\Lc g),\\
					B(iQ,f)=B(\Lambda Q, f)=B(\partial_j Q, f)=0,\,\,j=1,\dots, 6.\\
								\end{split}
			\end{equation}
            
      Another important players in this section are the linearized energy
	\begin{equation}\label{quadratic}
		\Phi(v):=B(v,v)=\frac{1}{2}\langle Lv, v\rangle_{L^2}=\frac{1}{2}\langle L_+v_1,v_1\rangle_{L^2}+\frac{1}{2}\langle L_-v_2,v_2\rangle_{L^2}		
	\end{equation}
    and  the generator of scaling symmetry
	\begin{equation}\label{genera}
		\Lambda f=f+x\cdot\nabla f=\frac{d}{d\lambda}	\left.\left[ \lambda f(\lambda x)\right]\right|_{\lambda=1}.
	\end{equation}
	The last one is skew-symmetric in $\dot{H}^2(\R^6)$. Note that $\Lambda Q$ and $Q$ are orthogonal functions in $\HR$.	
	
	The first result is the following
	\begin{lemma}\label{firstcoerc}
		For all $f\in\HRR$ we have
		\begin{itemize}
			\item[(i)] $\langle L_+f,f\rangle_{L^2}\geq c \|f\h^2$, if $f \perp \operatorname{span} \{Q, \Lambda Q, \partial_j Q, j=1,\dots,6$\} in $\Dot{H}^2$.
			\item[(ii)] $\langle L_-f,f\rangle_{L^2}\geq c \|f\h^2$, if $f \perp Q$ in $\Dot{H}^2$.
		\end{itemize}
	\end{lemma}
	\begin{proof}
		By a direct calculation one may see that $L_-Q=L_+\Lambda Q=L_+\partial_j Q=0$, for $j=1,\dots,6$. In addition, by \eqref{eliptica},  $L_+Q=\Delta^2 Q-5Q^5=-4\Delta^2Q$, which implies
		\begin{equation}\label{lmQ}
			\langle L_+Q,Q\rangle_{L^2}=-4\| Q\h^2<0.
		\end{equation}
		Now, considering that $Q$ is the minimizer of the Sobolev quotient \[ \mathcal{J}(h):=\frac{\| h\h^2}{\| h\|_{L^6}^2},
		\]
		on $\HRC$. If we write $h=f+ig$, a straightforward computation gives us that 
        $$ 
        \left.\frac{d^2}{d \epsilon^2}\mathcal{J}(Q+\epsilon h)\right|_{\epsilon=0}\geq 0
        $$ 
        and together with the Pohozaev identity $\| Q\h^2=\|Q \|_{L^6}^6$, we deduce
		\begin{equation}\label{nonneg}
				\langle L_+f,f\rangle_{L^2}+	\langle L_-g,g\rangle_{L^2}\geq -4\| Q\h^{-2}\left(\int \Delta Q\Delta f\right)^2=-4\| Q\h^{-2} \langle Q, f\rangle_{\dot{H}^2}^2.
				\end{equation}
	Hence, $L_-$ is non-negative and $L_+$ is non-negative if $\langle Q, f\rangle_{\dot{H}^2}=0$.
	Now we focus on characterizing the kernel of the operators $L_-$ and $L_+$. We first look for $\Dot{H}^2$ solution to 
    \begin{equation}\label{L+f}
    L_+ f = 0.
    \end{equation}
    Inspired by the work of Rey \cite{Rey}, we use the stereographic projection of the sphere $S^6$ on the euclidean space $\mathbb{R}^6$, $\Pi : S^6\setminus\{N\} \rightarrow \mathbb{R}^6$ given by the relations
    \[
    y_i = x_i \Omega(x) \quad \mbox{for} \quad 1\leq i \leq 6, \quad \mbox{and} \quad y_7 = \frac{|x|^2-1}{1+|x|^2},
    \]
    where $y =(y_1, \cdots,y_7) \in S^6$, $x \in \mathbb{R}^6$ and $\Omega(x) = \frac{2}{1+|x|^2}$. Recall that the Riemannian metric for the sphere $S^6$ is related to the metric of $\mathbb{R}^6$ by $g_{S^6} = \Omega^2(x) g_{\mathbb{R}^6}$. Following the work of Paneitz \cite{Paneitz} we know that for a Riemannian manifold of dimension $d =6 $, there exists a fourth-order, conformally invariant differential operator, called the Paneitz operator $P_g$. In flat Euclidean space, it coincides with the bilaplacian ($P_{\mathbb{R}^6} = \Delta^2$). Moreover, Paneitz \cite[Theorem 1]{Paneitz} gives the transformation formula 
    \[
    \Delta^2 f = \Omega^5 P_{S^6} \phi,
    \]
    where $\phi : S^6 \to \mathbb{C}$ defined by
    \begin{equation}\label{phidef}
    f(x) = \Omega(x) \phi(y).
    \end{equation}
    
    The computation of the Paneitz operator on the sphere could be long and tedious. Fortunately, Branson \cite[Theorem 2.8]{Branson}, gives a exact formula for $P_{S^6}$ in terms of the spherical Laplacian,
    \[
    P_{S^6} = (-\Delta_{S^6} +4)(-\Delta_{S^6}+6).
    \]
    Therefore, the equation \eqref{L+f} becomes
    \begin{align*}
    \Omega^5(x) (-\Delta_{S^6} +4)(-\Delta_{S^6}+6) \phi(y) = 5 Q^4(x) \Omega(x) \phi(y).
    \end{align*}
    Moreover, using the explicit formula \eqref{groundstate} for the ground state we have
    \[
    \Omega^5(x) (-\Delta_{S^6} +4)(-\Delta_{S^6}+6) \phi(y) = 120 \Omega^5(x)\phi(y),
    \]
    which yields
    \begin{align}\label{EQ:SphericalL+}
    (-\Delta_{S^6} +4)(-\Delta_{S^6}+6) \phi(y) = 120\phi(y).
    \end{align}
    In order to find the solutions to this equation, we write 
    \[
    \phi(y) = \sum_{j=0}^\infty\sum_{m=1}^{\dim(H_{j})} a_j^{m} Y^m_j(y)
    \]
    in terms of the orthonormal basis of $L^2(S^6)$ generated by the eigenfunctions of $-\Delta_{S^6}$. It is known that the eigenvalues are of the form $\lambda_j^m = j(j+5)$. Using this spherical harmonics expansion, equation \eqref{EQ:SphericalL+} takes the form
    \begin{align}\label{EQ:egvproblem}
    \sum_{j=0}^\infty\sum_{m=1}^{\dim(H_{j})} a_j^{m}[ (\lambda_j^m+4)(\lambda_j^m+6) -120] Y^m_j(y) =  0.
    \end{align}
    Since all the $Y^m_j$ are orthogonal, one can only have $a_j^m \neq 0$ if 
    \[
    (\lambda_j^m+4)(\lambda_j^m+6) -120 = 0,
    \]
    thus, the positive solution is $\lambda_j^m = 6$, which corresponds to $j=1$. In $S^6$, the eigenspace $H_1$ has dimension $7$, with eigenfunctions being the coordinate functions $Y_1^m =  y_m$. Going back to the original variable $x$ we find seven independent solutions to \eqref{L+f}. Indeed, for $1\leq j \leq 6$, 
    \[
    f_j(x) = x_j \Omega^2(x) = c_j \partial_{x_j} Q(x),
    \]
    and
    \[
    f_7(x) = \Omega(x) \frac{|x|^2-1}{1+|x|^2} = c_7 \Lambda Q(x).
    \]
    Thus, we conclude that $\ker L_+$ is generated by $\operatorname{span}\{\Lambda Q, \partial_j Q, j=1,\dots,6\}$. An analogous computation shows that $\ker L_-$ is generated only by $\{Q\}$. 

    Now we turn our attention to the coercivity property. We first note that, if $f \perp Q$ in $\Dot{H}^2$, then the corresponding function $\phi $ is orthogonal to the first eigenfunction of $\Delta_{S^6}$ on the sphere, namely $\phi_0 \equiv 1$. We denote the eigenspace related to $\phi_0$ by $H_0$. Since the second eigenvalue of $P_{S^6}$ is $120$, we know that on $H_0^\perp$ we have $P_{S^6} \geq 120 I$. A simple algebraic computation shows that
    \[
    P_{S^6} - 24I \geq \frac{4}{5}P_{S^6}.
    \]
    Therefore, using once again the stereographic projection, we have
    \begin{align*}
    (L_-f,f) &= \int_{S^6} \phi(y)(P_{S^6}-24)\phi(y) dy \\
    &\geq \frac{4}{5}\int_{S^6} \phi(y)P_{S^6}\phi(y) dy \\
    &=\frac{4}{5}\| \Delta f\|_{2}^2
    \end{align*}
    proving the coercivity for $L_-$ on $\{Q\}^\perp$. For $L_+$ we note that if $f\perp \operatorname{span} \{Q, \Lambda Q, \partial_j Q, j=1,\dots,6\}$, then the corresponding function $\phi$ is orthogonal to $H_0$ and $H_1$. Since the third eigenvalue for $P_{S^6}$ is $360$ we know that on $(H_0 \oplus H_1)^\perp$ we have $P_{S^6} \geq 360$ which yields 
    \[
    P_{S^6} -120I \geq \frac{2}{3}P_{S^6}.
    \]
    Thus,
    \begin{align*}
    (L_+f,f) &= \int_{S^6} \phi(y)(P_{S^6}-120)\phi(y) dy \\
    &\geq \frac{2}{3}\int_{S^6} \phi(y)P_{S^6}\phi(y) dy \\
    &=\frac{2}{3}\| \Delta f\|_{2}^2 
    \end{align*}
    proving the desired coercivity for $L_+$.
 	\end{proof}
    The next lemma is a well known result and we will only give a sketch of the proof. The reader can check \cite{CGNT, DM} for complete details. 
	\begin{lemma}\label{Spectrum}	Let $\sigma(\mathcal{L})$ be the spectrum of $\Lc$, defined in $L^2(\R^6, \C)$ with domain $H^4(\R^6, \C)$ and let $\sigma_{ess}(\Lc)$ be its essential spectrum. Then
		\[
		\sigma_{ess}(\Lc)=i\R,\quad \sigma\cap \R=\{-e_0,0,e_0\},\quad \hbox{with }e_0>0.
		\]
		Moreover, $e_0$ and $-e_0$ are simple eigenvalues of $\Lc$ with eigenfunctions $\Yc_+$ and $\Yc_-=\bar{\Yc}_+\in\Sc$, respectively. Seen as an operator from $\HRC$ to $\dot H^{-2}(\R^6,\C)$, $\Lc$ has kernel $\operatorname{span} \{iQ, \Lambda Q, \partial_j Q, j=1,\dots,6\}$.
	\end{lemma}		
			\begin{proof}[Sketch of the proof]
				 	
					To find a complex eigenvalue $e_0$ for $\mathcal{L} \Yc = e_0 \Yc$, we decompose $\Yc$ into real and imaginary parts $\mathcal{Y}_1, \mathcal{Y}_2$. This leads to the coupled system:
                    \begin{equation}\label{sistY}
                        \begin{cases}
						L_+ \mathcal{Y}_1 = -e_0 \mathcal{Y}_2 \\ L_- \mathcal{Y}_2 = e_0 \mathcal{Y}_1,
					\end{cases}
                    \end{equation}
                    where $L_+$ and $L_-$ are the linearized operators around the ground state.
									Since $L_-$ is non-negative and self-adjoint, we can define its square root $L_-^{1/2}$. The system is transformed into an eigenvalue problem for the operator:$$P = L_-^{1/2} L_+ L_-^{1/2}.$$ From system \eqref{sistY} one can easily see that $e_0 \in \R$. If $P$ has a negative eigenvalue $-e_0^2$, that is, if there exists $f\in H^8$ such that $Pf=-e_0^2f$, then by choosing
					\[
					\Yc_1:=L_-^{\frac{1}{2}}f,\quad \Yc_2:=-\frac{1}{e_0}L_+L_-^{\frac{1}{2}}f
					\]
					we get a solution to system \eqref{sistY}, proving the existence of $\Yc_+$ and $\Yc_-$. 
										By Weyl's Theorem, since $P$ is a relatively compact perturbation of $\Delta^4$, its essential spectrum $\sigma_{ess}(P)$ is $[0, +\infty)$. To prove existence of such eigenvalue, one must show that the bottom of the spectrum of $P$ is strictly negative:$$\sigma_-(P) = \inf_{\|f\|=1} \langle Pf, f \rangle < 0.$$ The goal is to find a test function $F$ in the range of $L_-^{1/2}$ such that $\langle L_+ F, F \rangle < 0$.  Since $Q\notin L^2$, we need to use a variational argument. We set a truncated version $Q_a = \chi(x/a)Q$ where $a>0$ and $\chi$ is smooth radial function such that $\chi(r)=1$ for $r\leq 1$ and $\chi(r)=0 $ for $r\geq 2$. Straightforward calculations show that for sufficiently large $a$:$$\langle L_+ Q_a, Q_a \rangle = -4 \| Q\h^2 + O(a^{-2}) < 0.$$ Finally, for $\varepsilon>0$, set $f_\varepsilon:=L_-^{1/2}(L_-+\varepsilon)^{-1}Q_a$ and $F_\varepsilon:=L_-^{1/2}f_\varepsilon=Q_a-\varepsilon(L_-+\varepsilon)^{-1}Q_a$. Since $Q\notin L^2$, $L_-$ has trivial kernel in $L^2$, and the spectral theorem gives $\varepsilon(L_-+\varepsilon)^{-1}g\to0$ in $L^2$ for every $g\in L^2$. As $L_-\geq0$ and $Q^4$ is bounded and decays at infinity, $\|(L_-+1)^{1/2}g\|_{L^2}$ is equivalent to $\|g\|_{H^2}$. Applying the previous limit to $g=(L_-+1)^{1/2}Q_a$, we obtain $F_\varepsilon\to Q_a$ in $H^2$. Hence, $\langle Pf_\varepsilon,f_\varepsilon\rangle=\langle L_+F_\varepsilon,F_\varepsilon\rangle<0$ for $\varepsilon$ small, confirming the existence of the negative eigenvalue. The statement regarding the regularity of the eigenfunctions can be obtained by the same techniques as in \cite[Lemma 5.1]{DM}, and will be omitted here.
				\end{proof}
    For convenience, we define the following subspaces of $\HRC$
    \[
    G = \operatorname{span} \{ Q, iQ, \Lambda Q, \partial_j Q, j=1,\dots,6\}
    \]
    and
    \[
    \Tilde{G}^\perp = \{ v \in \Dot{H}^2; v \perp \operatorname{span} \{ iQ, \Lambda Q, \partial_j Q, j=1,\dots,6\}, \quad B(\Yc_+,v) = B(\Yc_-,v) =0 \}.
    \]
	Finally, we have the following result:
    \begin{lemma}\label{finalcoerc}
    Let $f \in G^\perp \cup \Tilde{G}^\perp$. Then,
    \[
    \Phi(f) \gtrsim \|f\|_{\Dot{H}^2}^2.
    \]
    \end{lemma}
    \begin{proof}
    First we note that for $f\in G^\perp$ the result follows from Lemma \ref{firstcoerc}. For $ f \in \Tilde{G}^\perp$ we adapt the co-dimension and compactness argument of \cite[Lemma 5.2]{DM} and \cite[Lemma 3.5]{CFR}.

We first claim that there is no two-dimensional subspace $V\subset\HRC$ with $V\cap\ker L=\{0\}$ and $\Phi\leq0$ on $V$. Indeed, write $h\in V$ as $h=\alpha Q+f+g$, with $f\in\ker L$ and $g\in G^\perp$. Since $B(f,\cdot)=0$ and $B(Q,g)=-2\langle Q,g_1\rangle_{\dot H^2}=0$, we have $\Phi(h)=\alpha^2\Phi(Q)+\Phi(g)$. Since $\dim V=2$, we may choose $h\in V\setminus\{0\}$ with $\alpha=0$, and we get $\Phi(g)\leq0$, so $g=0$ by Lemma \ref{firstcoerc}, and $h\in\ker L$, a contradiction.

Since $B(\Lc f,g)=-B(f,\Lc g)$, we have $B(\Yc_\pm,\Yc_\pm)=0$. By their decay at infinity, no nontrivial linear combination of $iQ$, $\Lambda Q$, $\partial_jQ$ belongs to $L^2$, while $\Yc_\pm\in L^2$. Applying the claim to $V=\operatorname{span}\{\Yc_+,\Yc_-\}$, we obtain $B(\Yc_+,\Yc_-)\neq0$.

Let $f\in\Tilde G^\perp\setminus\{0\}$. If $f=c\Yc_+$, then $0=B(\Yc_-,f)=cB(\Yc_-,\Yc_+)$, so $c=0$. Thus, $V=\operatorname{span}\{\Yc_+,f\}$ is two-dimensional and $\Phi(a\Yc_++bf)=b^2\Phi(f)$. Moreover, $V\cap\ker L=\{0\}$: if $a\Yc_++bf\in\ker L$, pairing with $\Yc_-$ gives $aB(\Yc_-,\Yc_+)=0$, so $a=0$, and $bf\in\ker L$ is $\dot H^2$-orthogonal to $\ker L$, so $bf=0$. By the claim, $\Phi(f)>0$.

Finally, assume by contradiction that there are $f_n\in\Tilde G^\perp$ with $\|f_n\|_{\dot H^2}=1$ and $\Phi(f_n)\to0$. Up to a subsequence, $f_n\rightharpoonup f$ weakly in $\HRC$, and $f\in\Tilde G^\perp$. Since $\Phi(f_n)=\frac12-\frac12\int Q^4(5f_{n,1}^2+f_{n,2}^2)\to0$, the decay of $Q$ gives $\int Q^4(5f_1^2+f_2^2)=1$. Thus, $f\neq0$ and $\Phi(f)\leq\liminf_n\Phi(f_n)=0$, a contradiction.
    \end{proof}
	
\section{Construction of Stable solutions}
Throughout this section we use the following Strichartz space: 
\[
\dot{S}(I) = L^\infty_t \dot{H}^2_x \cap L^{10}_t\dot{H}^{2,30/13}_x \cap L^5_t\dot{H}^{2,30/11}_x.
\]
We regard $X=\HRC$ as a real Hilbert space, with dual $X^*=\dot H^{-2}(\R^6,\C)$ through the pairing $$\langle f,g\rangle=\RE\int f\bar g.$$ The operator $L:X\to X^*$ is bounded and symmetric, since $\|Q^4f\|_{\dot H^{-2}}\lesssim\|Q^4f\|_{L^{6/5}}\lesssim\|Q\|_{L^6}^4\|f\|_{\dot H^2}$. The operator $J:X^*\supset D(J)\to X$, with $D(J)=\dot H^{-2}\cap\dot H^2$, is densely defined and closed, and $J^*=-J$.

We invoke the work of \cite{SPECTRAL} in order to obtain a decomposition of the space $\Dot{H}^2$ into a stable, unstable and center spaces. 
We start by proving a Lemma regarding the generalized kernel of $\mathcal{L}$ modulo the kernel of $L$. 
\begin{lemma}\label{gKer}
The generalized kernel of $\mathcal{L}$ modulo $\ker L$ is trivial.
\end{lemma}
\begin{proof}
Let $v  \in \HRC$ satisfying $\mathcal{L}^2 v = 0$, and $Lv \neq 0$. Then, by the characterization of $\ker \mathcal{L}$ given in Lemma \ref{Spectrum} 
\[
\mathcal{L} v = c_1 \partial_1 Q+\dots+c_6\partial_6 Q+c_7 \Lambda Q + ic_8 Q.
\]
Since $\mathcal{L}$ is a bounded operator from $ \HRC$ to $\dot{H}^{-2}(\R^{6},\C)$, and $\mathcal{L}v\neq0$ since $Lv\neq0$, it suffices to show that no nontrivial linear combination of $\Lambda Q, iQ, \partial_j Q$ belongs to $\Dot{H}^{-2}$. Computing Fourier transforms, we see that, for $\alpha>0$,
$$
\mathcal F[{ (1+|\cdot|^2)^{-\alpha}}](\xi)
=
\frac{2\pi^3}{\Gamma(\alpha)}
\left(\frac{|\xi|}{2}\right)^{\alpha-3}
K_{\alpha-3}(|\xi|),
$$
where $K_{\nu}$ is the modified Bessel function of second kind of order $\nu$. Its asymptotics near $\xi = 0$ is known, so that
$$\widehat Q(\xi)
=
16\pi^3\,384^{1/4}|\xi|^{-4}
-4\pi^3\,384^{1/4}|\xi|^{-2}
+O(|\log|\xi||),$$
and
$$\widehat{\Lambda Q}(\xi)
=-16\pi^3\,384^{1/4}|\xi|^{-4}+12\pi^3\,384^{1/4}|\xi|^{-2}
+O(|\log|\xi||),$$
while $\widehat{\partial_j Q}=i\xi_j\widehat{Q}$ is odd. Since the $\dot H^{-2}$ norm splits into the norms of the even and odd parts, we immediately have $c_7=c_8=0$. Moreover, if $c_j=0$ for $j = 1, 2, ..., 6$ fails, in a small cone around $(c_1, c_2,...,c_6)\in \R^6$, namely where $|\sum_{j=1}^6
c_j \xi_j/|\xi||\gtrsim 1$, $|\xi|\lesssim1$, one has
$$
\Bigg|\bigg(\sum_{j=1}^6
c_j \xi_j\bigg) \hat Q(\xi)\Bigg|\gtrsim|\xi|^{-3},$$
which is incompatible with $\dot H^{-2}(\R^6,\C)$.
\end{proof}
By Lemma \ref{firstcoerc}, $$X=\operatorname{span}\{Q\}\oplus\ker L\oplus G^\perp,$$ with $\ker L=\operatorname{span}\{iQ,\Lambda Q,\partial_jQ,\ j=1,\dots,6\}$, $\langle LQ,Q\rangle<0$, $\langle LQ,f\rangle=0$ and $\langle Lf,f\rangle\gtrsim\|f\|_{\dot H^2}^2$ for $f\in G^\perp$. Thus the hypotheses of \cite[Theorem 2.1]{SPECTRAL} hold, and the quadratic form $\langle L\cdot,\cdot\rangle$ has exactly one negative direction. In view of Lemmas \ref{Spectrum} and \ref{gKer}, the index formula of \cite{SPECTRAL} shows that $\pm e_0$ are the only eigenvalues of $\Lc$ off the imaginary axis, and that they are simple. Hence, \cite[Theorem 2.1]{SPECTRAL} gives the following:

\begin{proposition} \label{P:SpaceDec}
\textit{The flow $e^{t\mathcal{L}}$ is a well-defined operator and there exist closed subspaces $E^u$, $E^s$ and $E^c$ of $\HRC$ such that}
\begin{itemize}
    \item[a)] $\dim E^u = \dim E^s = 1$.
    \item[b)] $e^{t\mathcal{L}}(E^{j}) = E^{j}$, $j=u,s,c$.
    \item[c)] $\langle Lu, u \rangle = 0$, $\forall u \in E^{j}$, $j=u,s$, and
    \[
        E^c = \{ u \in \HRC ; \langle Lu, v \rangle = 0, \, \forall v \in E^u \oplus E^s \}.
    \]
    \item[d)] $\left| e^{t\mathcal{L}}|_{E^c} \right| \leq C(1 + |t|), \, \forall t \in \mathbb{R}$.
    \item[e)] $E^c = \ker L \oplus E^e$ and $ \HRC= E^u \oplus E^s \oplus \ker L \oplus E^e$ and
    \[
        L \sim \begin{pmatrix}
        0 & 1 & 0 & 0 \\
        1 & 0 & 0 & 0 \\
        0 & 0 & 0 & 0 \\
        0 & 0 & 0 & L_e
        \end{pmatrix}, \quad
        \mathcal{L} \sim \begin{pmatrix}
        e_0 & 0 & 0 & 0 \\ 0 & -e_0 & 0 & 0 \\ 0 & 0 & 0 & A_{0e} \\
        0 & 0 & 0 & A_e
        \end{pmatrix}
    \]
    with $e_0>0$ as in Lemma \ref{Spectrum}, $L_e,A_{0e}$ bounded operators in $\HRC$, $A_e$ anti-self-adjoint with respect to $\langle L_e\cdot,\cdot\rangle$, and
    \[
        L_e \geq \epsilon > 0, \quad \langle L_e e^{tA_e}u, e^{tA_e}v \rangle = \langle L_e u, v \rangle.
    \]
\end{itemize}    
\end{proposition}
\begin{remark}
Also as a consequence of \cite[Theorem 2.1]{SPECTRAL}, we have that the eigenfunctions $\Yc_{+}$ and $\Yc_{-}$ constructed in Lemma \ref{Spectrum} belong to $E^u$ and $E^s$ respectively. Since $(L\Yc_+,\bar{\Yc}_+)=-2(L_-\Yc_2,\Yc_2)<0$, we replace $\Yc_-$ by a negative multiple of $\bar{\Yc}_+$, still denoted by $\Yc_-$, such that 
\begin{equation}\label{Normaliz}
    1 = (L\Yc_+,\Yc_-)
\end{equation}
\end{remark}
In order to construct the stable solution, we proceed as in \cite{CRITICAL}. We first estimate the flow $e^{t\mathcal{L}}$ on the central space $E^c$.

\begin{lemma}\label{L:CenterEst}
Let $v_0 \in E^c\cap L^2$ and consider $v(t) = e^{t \mathcal{L}}v_0$. Then, we have the following estimates.
\begin{align}
\label{E:1center}
&\| v(t)\|_{\dot{H}^2} \lesssim \langle t\rangle \|v_0\|_{\dot{H}^2} \\
\label{E:2center}
&\|v(t)\|_{L^2} \lesssim \|v_0\|_{L^2} + \langle t\rangle^2 \|v_0\|_{\dot{H}^2} \\
\label{E:3center}
&\|v\|_{\dot{S}([0,T])} \lesssim \langle T\rangle^2 \|v_0\|_{\dot{H}^2},\quad T>0.
\end{align}
\end{lemma}
\begin{proof}
The proof of this lemma is very similar to \cite[Lemma 5.2]{CRITICAL}, thus we omit some details. Using that $E^c = \ker L \oplus E^e$, we can decompose $v_0 = v_0^k + v_0^e$, and by the expression of $\mathcal{L}|_{E^c}$ we have
\[
v(t) = \begin{pmatrix}
    v_0^k + \int_0^t A_{0e}e^{\tau A_e} v_0^e d\tau \\
    e^{t A_e}v_0^e
\end{pmatrix}.
\]
In order to control the second row we use item e) of Proposition \ref{P:SpaceDec} to deduce
\[
\| e^{tA_e}v_0^e\|^2_{\dot{H}^2} \lesssim \langle L_e e^{tA_e}v_0^e, e^{tA_e}v_0^e\rangle = \langle L_e v_0^e, v_0^e \rangle \lesssim \|v_0\|^2_{\dot{H}^2}. 
\]
Therefore, using the boundedness of $A_{0e}$ in $\HRC$  and the estimate above we have
\begin{align*}
\|v(t)\|_{\dot{H}^2} &\lesssim \|v_0\|_{\dot{H}^2} + \int_0^t \|A_{0e}e^{\tau A_e} v_0^e\|_{\dot{H}^2} d\tau \\
&\lesssim \langle t \rangle \|v_0\|_{\dot{H}^2},
\end{align*}
and thus \eqref{E:1center} is proved. In order to conclude \eqref{E:2center} we use the equation for $v(t)$,
\[
i\partial_t v = \Delta^2 v - Q^4(5v_1 + iv_2),
\]
where $v(t) = v_1(t) + i v_2(t)$. Multiplying the equation by $\overline{v}$, integrating in time and space and taking the imaginary part and using the Sobolev embedding yields
\[
\|v(t)\|_{L^2}^2 - \|v_0\|_{L^2}^2 = 8\int_0^t\int_{\R^6} Q^4 v_1v_2 dxds \lesssim t \|Q\|_{L^6}^4 \|v\|_{L^\infty_t \dot{H}^2}^2.
\]
Using the estimate \eqref{E:1center} we conclude \eqref{E:2center}. To establish \eqref{E:3center} we use the Strichartz estimate for $e^{it\Delta^2}$. First, we partition the interval $[0,T]$ into small pieces 
\[
[0,T] = \bigcup_{j=0}^N I_j \quad \text{with} \quad I_j = [\eta j, \eta(j+1)], \,\, I_N = [\eta N, T]
\]
with $\eta>0$ a small parameter. In each interval $I_j$, using the Strichartz estimate (\cite[Proposition 3.1 and (3.9)]{Pausader}) and the Duhamel formula, we have
\begin{align*}
\|v\|_{\dot{S}(I_j)} &\lesssim \|v(\eta j)\|_{\dot{H}^2} + \| \nabla (Q^4(5v_1 + iv_2))\|_{L^2_tL^{3/2}} \\
&\lesssim \|v(\eta j)\|_{\dot{H}^2} + \| 4 Q^3 \nabla Q (5v_1 + iv_2)\|_{L^2_tL^{3/2}} + \| Q^4 \nabla (5v_1 + iv_2)\|_{L^2_tL^{3/2}}.
\end{align*}
By Hölder's inequality and Sobolev embedding, we get
\begin{align*}
\|v\|_{\dot{S}(I_j)} &\lesssim \|v(\eta j)\|_{\dot{H}^2} + \eta^{1/2} (\|Q\|_{L^{18}}^3 \|\Delta Q\|_{L^2} + \|Q\|_{L^{12}}^4)\|v\|_{\dot{S}(I_j)}.
\end{align*}
Choosing $\eta$ small enough, and using \eqref{E:1center} we get
\[
\|v\|_{\dot{S}(I_j)} \lesssim \langle \eta j\rangle \| v_0\|_{\dot{H}^2}.
\]
Therefore, summing in $j$ we conclude \eqref{E:3center}.
\end{proof}
Next, we deduce a nonhomogeneous estimate for $e^{t \mathcal{L}}$.
\begin{lemma}\label{L:centerest2}
Let $T>0$ and $f\in L^1_t\dot{H}^2_x([0,T]\times\R^6)$ with $f(s)\in E^c$ for almost every $s$. Define 
\[
z(t,x) = \int_0^t e^{(t-s)\mathcal{L}} f(s) ds \quad \text{and} \quad w(t,x) = \int_t^T e^{(t-s)\mathcal{L}} f(s) ds.
\]
Then,
\begin{align}\label{NonHomogenous}
\|z\|_{\dot{S}([0,T])} + \|w\|_{\dot{S}([0,T])} \lesssim \langle T\rangle^2 \|f\|_{L^1_t \dot{H}^2_x}.
\end{align}
\end{lemma}
\begin{proof}
Once again, the proof is very similar to \cite[Lemma 5.4]{CRITICAL}, so we keep it short. We focus on the estimate for $z(t)$ since the estimate for $w(t)$ is analogous. We first note that $z(t,x)$ satisfies the equation
\[
i\partial_t z = \Delta^2 z -Q^4(5z_1 +iz_2) +if.
\]
Dividing the interval $[0,T]$ as in Lemma \ref{L:CenterEst} and using Strichartz estimates we get 
\begin{align*}
\|z\|_{\dot{S}(I_j)} \lesssim \|z(\eta j)\|_{\dot{H}^2} + \eta^{1/2} \|z\|_{\dot{S}(I_j)} + \|f\|_{L^1_t \dot{H^2}}.
\end{align*}
On the other hand, using \eqref{E:1center} we can estimate
\[
\|z(t)\|_{\dot{H}^2} \leq \int_0^t \| e^{(t-s)\mathcal{L}} f\|_{\dot{H}^2} ds \lesssim \langle t\rangle \|f\|_{L^1_t \dot{H}^2_x}.
\]
Choosing $\eta$ small enough and using the estimate above we end up with
\[
\|z\|_{\dot{S}(I_j)} \lesssim \langle \eta j\rangle \|f\|_{L^1_t \dot{H}^2_x},
\]
and summing in $j$ we conclude the result.
\end{proof}
In order to perform a fixed point argument to construct stable solutions, we need a technical Lemma on $R(v)$.  
\begin{lemma}\label{L:estR}
Consider $R(v)$ as defined in Section \ref{Sec2}. We have the following estimates:
\begin{itemize}
\item[(1)] \[
\| R(f) - R(g)\|_{L^{6/5}} \lesssim (\|f\|_{L^6} + \|g\|_{L^6} + \|f\|_{L^6}^4 + \|g\|_{L^6}^4)\|f-g\|_{L^6}
\] 
\item[(2)]\[
\| R(f) - R(g)\|_{L^{2}} \lesssim (\|f\|_{L^{10}} + \|g\|_{L^{10}} + \|f\|_{L^{10}}^4 + \|g\|_{L^{10}}^4)\|f-g\|_{L^{10}}
\]
\item[(3)] \[
\| \Delta (R(f)-R(g))\|_{L^2} \lesssim \|\Delta (f-g)\|_{L^{30/11}}(\|\Delta f\|_{L^{30/11}} + \|\Delta g\|_{L^{30/11}} + \|\Delta f\|_{L^{30/11}}^4 + \|\Delta g\|_{L^{30/11}}^4)
\] 
\end{itemize}
\end{lemma}
\begin{proof}
Recall that $G(z)=|1+z|^4(1+z)-1-3z-2\bar z$ is a polynomial in $z$ and $\bar z$ of degree $5$ with $G(0)=0$ and $DG(0)=0$, where $D$ denotes either $\partial_z$ or $\partial_{\bar z}$. Hence $|DG(z)|\lesssim|z|+|z|^4$ and $|D^kG(z)|\lesssim1+|z|^{5-k}$ for $k=2,3$, and the mean value theorem gives 
\begin{align} \label{EQ:Rest1}
&|G(z)-G(z')|\leq C|z-z'|(|z| + |z'| + |z|^4 +|z'|^4)  \\ \label{EQ:Rest2}
&|D(G(z)-G(z'))| \leq C|z-z'|(1+|z|^3 + |z'|^3) .
\end{align}
Similarly, one also has
\begin{align} \label{EQ:Rest3}
|D^2(G(z)-G(z'))|\leq C|z-z'|(1+ |z|^2 + |z'|^2).
\end{align}
Since $R(f)-R(g)=iQ^5\big(G(Q^{-1}f)-G(Q^{-1}g)\big)$, \eqref{EQ:Rest1} gives $|R(f)-R(g)|\lesssim|f-g|\big(Q^3(|f|+|g|)+|f|^4+|g|^4\big)$, and (1) and (2) follow from H\"older's inequality, since $Q\in L^6\cap L^{10}$. To prove (3), recall that $R(f) = iQ^5G(Q^{-1}f)$; a direct computation yields
\begin{align}
-i\Delta(R(f)) = &(20Q^3|\nabla Q|^2 + 5Q^4\Delta Q)G(Q^{-1}f) \nonumber \\ \label{EQ:Rest4}
&+ (10Q^4\nabla Q \nabla (Q^{-1}f) + Q^5\Delta (Q^{-1}f))DG(Q^{-1}f) \\ \nonumber
&+ Q^5|\nabla (Q^{-1}f)|^2 D^2G(Q^{-1}f).
\end{align}
Now we estimate each coefficient on the expression above. First, observe that
\begin{align*}
|\nabla Q| \lesssim \frac{Q}{1+|x|} \quad \text{and} \quad |\Delta Q| \lesssim \frac{Q}{(1+|x|)^2}.
\end{align*}
Therefore, we have
\begin{align*}
|20Q^3|\nabla Q|^2 + 5Q^4\Delta Q| &\leq C\frac{Q^5}{(1+|x|)^2}, \\
|10Q^4\nabla Q \nabla (Q^{-1}f) + Q^5\Delta (Q^{-1}f)| &\leq C Q^4 \left(|\Delta f| + \frac{|\nabla f|}{1+|x|} + \frac{|f|}{(1+|x|)^2}\right), \\
|Q^5|\nabla (Q^{-1}f)|^2| &\leq CQ^3\left(|\nabla f|^2 + \frac{|f|^2}{(1+|x|)^2}\right).
\end{align*}
Using the estimates above, \eqref{EQ:Rest1}, \eqref{EQ:Rest2}, \eqref{EQ:Rest3} and the identity \eqref{EQ:Rest4} one has 
\begin{align*}
|\Delta(R(f)-R(g))| \leq C(A + B +C +D+E),
\end{align*}
where
\begin{align*}
&A = \frac{1}{(1+|x|)^2}|f-g|(Q^3(|f|+|g|) + |f|^4 +|g|^4)\\
&B = |f-g|\left(\frac{|f|+|g|}{(1+|x|)^2} +\frac{|\nabla f|+|\nabla g|}{(1+|x|)} + |\Delta f| +|\Delta g|\right)(Q^3 +|f|^3 +|g|^3)\\
&C = \left( \frac{|f-g|}{(1+|x|)^2} + \frac{|\nabla(f-g)|}{(1+|x|)} + |\Delta (f-g)| \right)(Q^3(|f|+|g|) + |g|^4+|f|^4)\\
&D = |f-g|\left(\frac{|f|^2+|g|^2}{(1+|x|)^2} + |\nabla f|^2 + |\nabla g|^2\right)(Q^2 + |f|^2+|g|^2)\\
&E = \left(|\nabla (f-g)| + \frac{|f-g|}{(1+|x|)}\right)\left(|\nabla f|+|\nabla g| +\frac{|f|+|g|}{(1+|x|)}\right)(Q^3 + |f|^3 +|g|^3).
\end{align*}
Finally, we need to estimate these five terms in $L^2$. Note that each of them is a sum of products of five factors. Using Hardy inequality, we have
\[
\left\| \frac{|f|}{1+|\cdot|} \right\|_{L^p} \lesssim \|\nabla f\|_{L^p}
\]
for $p= 5, \frac{30}{11}$. We also note that, from the Sobolev embedding, $\|f\|_{L^{30}} \lesssim \|\nabla f\|_{L^5} \lesssim \|\Delta f\|_{L^{30/11}}.$ When estimating terms $A$ through $E$ there are four different types of terms. To estimate the first type, we combine Hölder and Hardy inequalities and Sobolev embedding to deduce
\begin{align*}
\left\| \frac{abcde}{(1+|x|)^2} \right\|_{L^2} &\leq C\|\nabla a\|_{L^5}\|\nabla b\|_{L^5}\|c\|_{L^{30}}\|d\|_{L^{30}}\|e\|_{L^{30}} \\
&\leq C\|\Delta a\|_{L^{30/11}}\|\Delta b\|_{L^{30/11}}\|\Delta c\|_{L^{30/11}}\|\Delta d\|_{L^{30/11}}\|\Delta e\|_{L^{30/11}}.
\end{align*}
The second type of term is estimated similarly by
\begin{align*}
\left\| \frac{|\nabla a|bcde}{(1+|x|)} \right\|_{L^2} &\leq C \|\Delta a\|_{L^{30/11}} \|b\|_{L^{30}} \|c\|_{L^{30}}\|d\|_{L^{30}}\|e\|_{L^{30}} \\
&\leq C\|\Delta a\|_{L^{30/11}}\|\Delta b\|_{L^{30/11}}\|\Delta c\|_{L^{30/11}}\|\Delta d\|_{L^{30/11}}\|\Delta e\|_{L^{30/11}}.
\end{align*}
Using the same strategy, one can estimate the third
\[
\||\Delta a| bcde \|_{L^2}\leq C\|\Delta a\|_{L^{30/11}}\|\Delta b\|_{L^{30/11}}\|\Delta c\|_{L^{30/11}}\|\Delta d\|_{L^{30/11}}\|\Delta e\|_{L^{30/11}}
\]
and the fourth type of term
\[
\| \,|\nabla a||\nabla b| cde\|_{L^2}\leq C\|\Delta a\|_{L^{30/11}}\|\Delta b\|_{L^{30/11}}\|\Delta c\|_{L^{30/11}}\|\Delta d\|_{L^{30/11}}\|\Delta e\|_{L^{30/11}}.
\]
Therefore, we can estimate terms $A$ through $E$, and using Young's inequality, we get
\[
\| \Delta (R(f)-R(g))\|_{L^2} \leq C\|\Delta (f-g)\|_{L^{30/11}}(\|\Delta f\|_{L^{30/11}} + \|\Delta g\|_{L^{30/11}} + \|\Delta f\|_{L^{30/11}}^4 + \|\Delta g\|_{L^{30/11}}^4)
\]
finishing the proof.
\end{proof}

We are now in position to state and prove the following result. Recall that, from item e) of Proposition \ref{P:SpaceDec}, we have the following decomposition $ \HRC= E^u \oplus E^s \oplus E^c$. 
\begin{theorem}\label{T:SolLinEq}
There exists a constant $C>0$ such that, for every
$\lambda\in(0,e_0]$ and $y_0^-\in(-\delta,\delta)$,
with $\delta=\frac{1}{4C}\min\{\lambda,\lambda^4\}$,
there exist unique $y_0^+\in\mathbb{R}$ and
$v^c(0)\in E^c\cap L^2$ such that the solution $v$
to \eqref{EQ:Linearized} with initial data
\[
    v(0)=y_0^+\Yc_++y_0^-\Yc_-+v^c(0)
\]
belongs to $B_{\delta,\lambda}$, defined in \eqref{EQ:ball}. Moreover, $\|v(t)\|_{\dot{H}^2}\leq C\delta e^{-\lambda t}$ and

\begin{align*}
\begin{cases}
\|v(t)\|_2 \leq C\delta e^{-\lambda t}, \quad |y_0^+| + \|v^c(0)\|_{\dot{H}^2} \leq C|y_0^-|^{2} \\
\|v\|_{\dot{S}([t,\infty))} \leq C^2\delta e^{-e_0 t}.
\end{cases}
\end{align*}
For any $y_0^-,y_0'^-\in(-\delta,\delta)\setminus\{0\}$ with the same sign, the corresponding solutions $v(t,x)$ and $v'(t,x)$ differ by a time translation, that is, there exists $T=T(y_0,y_0')$ such that $v(t) = v'(t+T)$.
\end{theorem}
\begin{proof}
We follow the same strategy of \cite[Theorem 5.5]{CRITICAL}. We start by writing 
\begin{align}\label{EQ:DecInH2}
v = y^+\Yc_+ + y^-\Yc_- +v^c
\end{align}
with $y^\pm = (L\Yc_\mp,v)$. Defining
\[
R_+(v) = (L\Yc_-,R(v)), \quad R_-(v) = (L\Yc_+,R(v)) \quad \text{and} \quad R_c(v) = R(v)-R_+(v)\Yc_+-R_-(v)\Yc_-,
\]
and using the normalization \eqref{Normaliz}, the equation \eqref{EQ:Linearized} reduces to the following system:
\begin{align}\label{EQ:reducedSystem}
\begin{cases}
\dot{y}^- = -e_0y^- + R_-(v) \\
\dot{y}^+ = e_0y^+ + R_+(v) \\
\partial_t v^c = \mathcal{L}v^c + R_{c}(v).
\end{cases}
\end{align}
Since we are looking for exponential decaying solutions, the lack of decay in the center and unstable directions of the linear flow $e^{t\mathcal{L}}$, the Duhamel expression for the system above becomes
\begin{align}\label{EQ:DuhamelSystem}
\begin{cases}
y^-(t) = e^{-e_0t}y_0^- + \int_0^t e^{-e_0(t-s)} R_-(v(s)) ds \\
y^+(t) = -\int_t^\infty e^{e_0(t-s)}R_+(v(s)) ds \\
v^c(t) = -\int_t^\infty e^{\mathcal{L}(t-s)}R_c(v(s))ds.
\end{cases}
\end{align}
Now we perform a contracting argument of the operator
\[
(\Tilde{y}^{-},\Tilde{y}^{+}, \Tilde{v}^c) = F(y^-,y^+,v^c)
\]
on the ball defined by
\begin{align}\label{EQ:ball} B_{\delta,\lambda} = \{ &(y^{-},y^{+}, v^c) \in \left(C([0,\infty))\right)^2 \times \dot{S}([0,\infty)): \\&\sup_{t\geq 0}|e^{\lambda t}y^\pm (t)| \leq 2\delta, \sup_{t\geq 0} e^{\lambda t}\|v^c\|_{\dot{S}([t,\infty))} \leq 2\delta \}. \end{align}
In order to estimate $\Tilde{y}^\pm(t)$, we first observe that, from Lemma \ref{L:estR} and \eqref{EQ:DecInH2}
\begin{align*}
|R_\pm(v(s))| &= |(L\Yc_\mp,R(v(s)))| \\
&= |(\pm e_0J\Yc_\mp, R(v(s)))| \\
&\lesssim \|\Yc_\mp\|_{L^6} \|R(v(s))\|_{L^{6/5}} \\
&\lesssim |y^+|^2 +|y^-|^2 + \|v^c\|_{\dot{H}^2}^2 + |y^+|^5 +|y^-|^5 + \|v^c\|_{\dot{H}^2}^5 \\
&\lesssim (2\delta)^2e^{-2\lambda s}.
\end{align*}
Therefore, using \eqref{EQ:DuhamelSystem} we get
\begin{align*}
\begin{cases}
e^{\lambda t}|\Tilde{y}^-(t)| \leq |y_0^-| + C\frac{\delta^2}{\lambda} \\
e^{\lambda t}|\Tilde{y}^+(t)|\leq C\delta^2 \frac{e^{-\lambda t}}{\lambda}.
\end{cases}
\end{align*}
 Since $\delta\leq\frac{\lambda}{C}$, we get $\sup_{t\geq 0}|e^{\lambda t}\Tilde{y}^\pm (t)| \leq 2\delta$. Now we estimate $\|\Tilde{v}^c\|_{\dot{S}([T,\infty))}$. First we split the time interval and write
 \begin{align*}
\| \Tilde{v}^c\|_{\dot{S}([T,\infty))} \leq A +B,
 \end{align*}
 where
 \begin{equation} \label{EQ:A}
A = \sum_{n\in \N} \left \| \int_t^{T+n}e^{(t-s)\mathcal{L}}R_c(v(s))ds \right \|_{\dot{S}([T+n-1,T+n])}
 \end{equation}
 and
 \begin{equation}\label{EQ:B}
B = \sum_{n\in \N} \left \| \int_{T+n}^\infty e^{(t-s)\mathcal{L}}R_c(v(s))ds \right \|_{\dot{S}([T+n-1,T+n])}.
 \end{equation}
 In order to estimate $A$ we use Lemmas \ref{L:centerest2} and \ref{L:estR} to get
 \begin{align*}
A &\lesssim \sum_{n\in \N} \|R_c(v)\|_{L^1_t \dot{H}^2([T+n-1,T+n])} \\
&\lesssim \sum_{n \in \N} (\|v\|_{\dot{S}([T+n-1,T+n])}^2 + \|v\|_{\dot{S}([T+n-1,T+n])}^5)\\
&\lesssim \sum_{n \in \N} \delta^2 e^{-2\lambda(T+n-1)} \\
&\leq \frac{C\delta^2}{\lambda} e^{-2 \lambda T}.
 \end{align*}
 To estimate $B$, splitting the integration interval  yields
 \begin{align*}
B &\leq \sum_{n\in \N}\sum_{m\geq n+1} \left \| \int_{T+m-1}^{T+m}e^{(t-s)\mathcal{L}}R_c(v(s)) ds\right\|_{\dot{S}([T+n-1,T+n])} \\
&\leq \sum_{n\in \N} \sum_{m\geq n+1} \int_{T+m-1}^{T+m} \| e^{(t-s)\mathcal{L}}R_c(v(s)) \|_{\dot{S}([T+n-1,T+n])}ds.
 \end{align*}
 Noticing that $|t-s|\leq m$, and using \eqref{E:3center}  we get
 \begin{align*}
B &\lesssim \sum_{n\in \N}\sum_{m\geq n+1} m^2\int_{T+m-1}^{T+m} \|R_c(v(s))\|_{\dot{H}^2} \\
&\lesssim \sum_{n\in \N}\sum_{m\geq n+1} m^2 \| R_c(v) \|_{L^1_t \dot{H}^2 ([T+m-1,T+m])}.
 \end{align*}
 Finally, interchanging the order of summation, summing in $n$ and using Lemma \ref{L:estR} we have
 \begin{align*}
     B &\lesssim \sum_{m\geq 2} m^3 \delta^2e^{-2 \lambda(T+m-1)} \\
     &\leq \frac{C\delta^2}{\lambda^4}e^{-2\lambda T}.
 \end{align*}
 Therefore, 
 \[
 \sup_{t\geq 0} e^{\lambda t}\|\Tilde{v}^c\|_{\dot{S}([t,\infty))} \leq \sup_{t\geq 0} e^{\lambda t}(A +B) \leq C(\frac{1}{\lambda } + \frac{1}{\lambda^4})\delta^2.
 \]
 Choosing $\delta = \frac{1}{4C}\min\{\lambda,\lambda^4\}$ we get
 $\sup_{t\geq 0} e^{\lambda t}\|\Tilde{v}^c\|_{\dot{S}([t,\infty))} \leq 2\delta$. This concludes the proof that the Duhamel map  given by \eqref{EQ:DuhamelSystem} maps $B_{\delta,\lambda}$ to itself. 
 
  Now we use similar arguments to conclude that this map is indeed a contraction on $B_{\delta,\lambda}$. To this end, we define the metric
  \[
  d(v,\Tilde{v}) = \sup_{t\geq 0}e^{\lambda t}|y^+(t)-\Tilde{y}^+(t)| + \sup_{t\geq 0}e^{\lambda t}|y^-(t)-\Tilde{y}^-(t)| + \sup_{t\geq 0}e^{\lambda t} \|v^c -\Tilde{v}^c\|_{\dot{S}([t,\infty))}
  \]
  on $B_{\delta,\lambda}$. If $v, v_* \in B_{\delta,\lambda}$, denote by $(\Tilde{y}^-,\Tilde{y}^+, \Tilde{v}^c) = F(y^-,y^+,v^c)$ and $(\Tilde{y_*}^-, \Tilde{y_*}^+, \Tilde{v_*}^c) = F(y_*^-,y_*^+,v_*^c)$.
  We note that
  \begin{align*}
e^{\lambda t}|\Tilde{y}^-(t) -\Tilde{y_*}^-(t)| \leq e^{(\lambda - e_0)t}\int_0^t e^{e_0s}|R_-(v(s))-R_-(v_*(s))|ds
  \end{align*}
and by Lemma \ref{L:estR} and \eqref{EQ:DecInH2} we get
\begin{align*}
e^{\lambda t}|\Tilde{y}^-(t) -\Tilde{y_*}^-(t)| &\leq Ce^{(\lambda - e_0)t} \int_0^t e^{e_0s}\|R(v(s))-R(v_*(s))\|_{L^{6/5}} ds \\
&\leq  C(2\delta)d(v,v_*)e^{(\lambda - e_0)t} \int_0^t e^{(e_0-2\lambda)s} ds \\
&\leq \frac{C}{\lambda}(2\delta)d(v,v_*).
\end{align*}
Similarly, one gets
\begin{align*}
e^{\lambda t}|\Tilde{y}^+(t) -\Tilde{y_*}^+(t)| \leq \frac{C\delta}{\lambda}d(v,v_*).
\end{align*}
Finally, by the same strategy as before,
\[
\|\Tilde{v}^c-\Tilde{v_*}^c\|_{\dot{S}([T,\infty))} \leq A + B,
\]
where 
 \[
 A = \sum_{n\in \N} \left \| \int_t^{T+n}e^{(t-s)\mathcal{L}}(R_c(v(s))-R_c(v_*(s)))ds \right \|_{\dot{S}([T+n-1,T+n])}
 \]
 and
 \[
  B = \sum_{n\in \N} \left \| \int_{T+n}^\infty e^{(t-s)\mathcal{L}}(R_c(v(s))-R_c(v_*(s)))ds \right \|_{\dot{S}([T+n-1,T+n])}.
 \]
 Using the same arguments used to estimate \eqref{EQ:A} and \eqref{EQ:B} we have
 \[
 A \leq \frac{C\delta}{\lambda}e^{-2\lambda T} d(v,v_*)
 \]
 and
 \[
 B \leq \frac{C\delta}{\lambda^4} e^{-2\lambda T}d(v,v_*).
 \]
 Collecting all previous estimates and choosing $\delta$ as before, we get
 \[
 d(F(y^-,y^+, v^c),F(y_*^-, y_*^+,v_*^c)) \leq \frac{1}{2} d(v,v_*)
 \]
 concluding that the map $F$ is a contraction, and thus by the Banach fixed point Theorem, the existence and uniqueness of the solution. Now we turn our attention to prove the remaining bounds on the solution. Defining another ball
 \[
\Tilde{B} = B_{\delta,\lambda}\cap \{v(t,x):\sup_{t\geq 0}e^{\lambda t}\|v(t)\|_{L^2} \leq 2(1+\|\Yc_+\|_{L^2}+\|\Yc_-\|_{L^2})\delta \}
 \]
 the same arguments show that $F$ maps $\Tilde{B}$ to itself. Using the estimates for $y^\pm$ and that $\Yc_\pm \in L^2$ it reduces to estimate $v^c$ in $L^2$. Using \eqref{E:2center} we have
 \[
 \|v^c(T)\|_{L^2} \lesssim \int_T^\infty\|R_c(v(s))\|_{L^2}ds + \int_T^\infty \langle T-s\rangle^2 \|R_c(v(s))\|_{\dot{H}^2}ds.
 \]
 Now we employ the same strategy as in \eqref{EQ:A} and \eqref{EQ:B}. The only missing part is to estimate 
 \[
 \|R_c(v)\|_{L^1_tL^2([T+n-1,T+n])}.
 \]
 To this end, we use item (2) of Lemma \ref{L:estR} and Sobolev embedding to write
 \begin{align*}
\|R_c(v)\|_{L^1_tL^2([T+n-1,T+n])} &\leq C(\|v\|_{L^{10}_tL^{10}([T+n-1,T+n])}^2 + \|v\|_{L^{10}_tL^{10}([T+n-1,T+n])}^5) \\
&\leq C (\|v\|_{\dot{S}([T+n-1,T+n])}^2 + \|v\|_{\dot{S}([T+n-1,T+n])}^5),
 \end{align*}
 and then proceed exactly as in \eqref{EQ:A} and \eqref{EQ:B}.  Now observe that, 
 \[
 B_{|y_0^-|,e_0} \subset B_{\delta,\lambda}.
 \]
  Therefore, the same arguments as before shows that the solution beginning in $B_{|y_0^-|,e_0}$ remains on this same space. Therefore, the same estimates for $|y^+(t)|$ and $\|v^c\|_{\dot{S}([t,\infty))}$ yields
 \[
 |y^+(0)| + \|v^c(0)\|_{\dot{H}^2} \leq C|y_0^-|^2
 \]
 and
 \[
 \|v\|_{\dot{S}([t,\infty))} \leq C^2\delta e^{-e_0 t}.
 \]
 Finally, if $0<y_0^-<y_0'^-<\delta$ (with the case of negative values being analogous), by the continuity and decay of $y'^-(t)$, there exists $T>0$ such that $y'^-(T)=y_0^-$, and thus by the uniqueness of solutions, $v(t) = v'(t+T)$. 
\end{proof}
In Theorem \ref{T:SolLinEq} we prove a uniqueness result on $B_{\delta,\lambda}$. In order to extend this uniqueness for solutions with exponential decay only on $\dot{H}^2$ norm (a priori) we need the following Lemma.
\begin{lemma}\label{L:decayH^2impdecayStr}
Let $v(t)$ be a solution to \eqref{EQ:Linearized} satisfying
\[
\|v(t)\|_{\dot{H}^2} \leq Ce^{-\lambda t}.
\]
Then,
\[
\|v\|_{\dot{S}([t,\infty))}\leq C e^{-\lambda t}.
\]
\end{lemma}
The proof of this Lemma follows from the Strichartz estimates, Lemmas \ref{L:CenterEst},\ref{L:centerest2}, \ref{L:estR} and a continuity argument, and will be omitted here. For the reader, we refer to the similar proof of \cite[Lemma 5.7]{CRITICAL}.
A direct consequence of Theorem \ref{T:SolLinEq} and Lemma \ref{L:decayH^2impdecayStr} is the following Corollary.
\begin{corollary}\label{C:SpecialSolutions}
There exist exactly two radial solutions $Q^\pm$ (up to time translation) of \eqref{BNLS} satisfying $E(Q)=E(Q^\pm)$ and
\begin{align*}
\begin{cases}
\| Q^\pm(t) -Q\|_{H^2}\leq Ce^{-e_0t}, \quad \forall t \geq 0 \\
\| Q^+(0)\|_{\dot{H}^2} > \|Q\|_{\dot{H}^2}, \quad \|Q^-(0)\|_{\dot{H}^2} <\|Q\|_{\dot{H}^2}.
\end{cases}
\end{align*}
If $u(t)$ is a solution to \eqref{BNLS} satisfying $E(u) = E(Q)$ and $\| u(t) -Q\|_{\dot{H}^2}\leq C e^{-\lambda t}$ for all $t\geq 0$, then there exists $T_\pm$ such that
\begin{align*}
\begin{cases}
u(t)=Q^+(t+T_+) \quad \text{if} \quad \|u(0)\|_{\dot{H}^2} > \|Q\|_{\dot{H}^2} \\
u(t)=Q^-(t+T_-) \quad \text{if} \quad \|u(0)\|_{\dot{H}^2} < \|Q\|_{\dot{H}^2}.
\end{cases}
\end{align*}
\end{corollary}
\begin{proof}
The construction of $Q^\pm$ follows from considering solution $v(t)$ to \eqref{EQ:Linearized} with $y_0$ positive or negative. Indeed, consider $u(t) = Q+v(t)$ and note that from Theorem \ref{T:SolLinEq}
\[
\|u(0)\|_{\dot{H}^2}^2 = \|Q\|_{\dot{H}^2}^2 +2y_0^- \Re (\Delta Q,\Delta \Yc_-)_{L^2} + O(|y_0^-|^2).
\]
Now we argue that $(\Delta Q,\Delta \Yc_-)_{L^2} \neq 0$. Indeed, if $(\Delta Q,\Delta \Yc_-)_{L^2} = 0$, then using the ground state equation \eqref{eliptica} we would have $B(\Yc_+,Q)=B(\Yc_-,Q) =0$, and then $Q \in \Tilde{G}^\perp$. But this would contradict Lemma \ref{finalcoerc} since $\Phi(Q) = -2 \|Q\|_{\dot{H}^2}^2$. Therefore, given $|y_0^-|$ small enough, the sign of $y_0^-$ defines the two solutions in Corollary \ref{C:SpecialSolutions}, by an application of Theorem \ref{T:SolLinEq}. Lemma \ref{L:decayH^2impdecayStr} and once again Theorem \ref{T:SolLinEq} yields the result.
\end{proof}
\begin{remark}\label{R:commentsOnSpecial}
Since $Q \notin L^2(\R^6)$, the solutions $Q^\pm \notin L^2(\R^6)$, although $(Q^\pm(t) -Q)\in L^2(\R^6)$. The eigenfunctions $\Yc_\pm$ are radial. Indeed, the spherical average of $\Yc_+$ does not vanish, since $\RE(\Delta\Yc_+,\Delta Q)_{L^2}\neq0$ (see the proof of Corollary \ref{C:SpecialSolutions}). As $\Lc$ commutes with rotations and $e_0$ is simple, $\Yc_+$ is radial, and so is $\Yc_-$. Consequently, the fixed point argument in Theorem \ref{T:SolLinEq} can be carried out in the closed subspace of radial functions, and, by uniqueness, $Q^\pm$ are radial, as stated in Corollary \ref{C:SpecialSolutions}. 
\end{remark}
\section{Modulation}\label{S:Modulation}
During this section, we perform a modulation analysis around the ground state for radial solutions to \eqref{BNLS}. Since we are in the radial setting, the spaces $G$ and $\Tilde{G}^\perp$ defined in section \ref{Sec2} no longer have the translation generators $\partial_jQ$. We start by defining the distance
\[
d(f) = \left| \|f\|_{\dot{H}^2}^2-\|Q\|_{\dot{H}^2}^2 \right|,
\]
and recalling the following profile decomposition
\begin{proposition}[\cite{Gerard}]\label{P:sobolevProfile}
Let $\{f_n\}$ be a radial bounded sequence in $\dot{H}^2(\R^6)$. Up to subsequence, there exist $J^* \in \{0\}\cup \N \cup\{\infty\}$, profiles $\{\phi^j\}_{j\leq J^*} \subset \dot{H}^2(\R^6)$ and a sequence of scaling parameters $\{\lambda_n^j\}_{j\leq J^*}$ such that
\[
f_n = \sum_{j=1}^J\phi_n^j + r_n^J,
\]
where $r_n^J \in \dot{H}^2$, $\phi_n^j = (\lambda_n^j)^{-1}\phi^j(\frac{x}{\lambda_n^j})$ and the scaling parameters satisfies a orthogonality condition
\[
\lim_{n\to \infty} \left(  \left|\frac{\lambda_n^k}{\lambda_n^j}\right| + \left|\frac{\lambda_n^j}{\lambda_n^k}\right| \right) = \infty.
\]
Moreover, we have the following decoupling
\[
\lim_{n\to \infty} (\|f_n\h^2 - \sum_{j=1}^J \|\phi^j\h^2 - \|r_n^J\h^2) = 0, 
\]
\[
\lim_{n\to \infty} (\|f_n\|_{L^6}^6 - \sum_{j=1}^J \|\phi^j\|_{L^6}^6 - \|r_n^J\|_{L^6}^6) = 0
\]
and the remainder satisfies
\[
\lim_{J\to J^*} \limsup_{n\to \infty} \|r_n^J\|_6 = 0.
\]
\end{proposition}
In order to prove the main result of this section, we first need the following lemma:
\begin{lemma}\label{L:auxMod}
Given $\ep >0$, there exists $\delta >0$ such that if $f \in \HR$ is radial with $E(f) = E(Q)$ and $d(f) < \delta$, then
\[
\inf_{\theta \in S^1,  \lambda >0} \left\| f- e^{i\theta}\lambda^{-1}Q\left(\frac{\cdot}{\lambda}\right) \right\|_{\dot{H}^2} < \ep.
\]
\end{lemma}
\begin{proof}
We argue by contradiction. If the claim is false, then it must exist $\ep_0 >0$ and a sequence of radial functions $f_n \in \HR$ such that
\begin{align}\label{constraint1}
    E(f_n) = E(Q), \quad d(f_n) \to 0,
\end{align}
but
\begin{align}\label{constraint2}
\inf_{\theta \in S^1,  \lambda >0} \left\| f_n- e^{i\theta}\lambda^{-1}Q\left(\frac{\cdot}{\lambda}\right) \right\|_{\dot{H}^2} \geq \ep_0.
\end{align}
Applying Proposition \ref{P:sobolevProfile} to the sequence $f_n$, we write
\[
f_n = \sum_{j=1}^{J} \phi_n^j + r_n^J.
\]
We first claim that $J^* \geq 1$. Indeed, if $J^* =0$, we would have
\[
f_n = r_n^0,
\]
and by $L^6$ decoupling this would imply $\|f_n\|_{L^6} \to 0$, which is a contradiction, since the constraint \eqref{constraint1} implies $\|f_n\|_{L^6} \to \|Q\|_{L^6}$. Now we claim that $J^* = 1$. Since $d(f_n) \to 0$ we have
\begin{align*}
\| Q\|_{\dot{H^2}}^2 &= \lim_{n\to \infty} \|f_n\h^2 
\geq \sum_{j=1}^{J^*} \| \phi^j \h^2.
\end{align*}
On the other hand, since $\|Q\h^2 = \|Q\|_{L^6}^6$, we get
\begin{align*}
\|Q\h^2 &= \lim_{n\to \infty} \|f_n\|_{L^6}^6 
= \sum_{j=1}^{J^*} \| \phi^j\|_{L^6}^6 
\leq C_{opt}^6 \sum_{j=1}^{J^*} \| \phi^j\h^6.
\end{align*}
The last two inequalities implies that
\[
\left(\sum_{j=1}^{J^*} \| \phi^j \h^2 \right)^3 \leq \sum_{j=1}^{J^*} \| \phi^j\h^6.
\]
Therefore, $J^* =1$, $\| \phi^1\h = \|Q\h$ and $\| \phi^1 \|_{L^6} = \|Q\|_{L^6}$. From this we conclude that $\phi^1$ is an optimizer for the critical Sobolev inequality, thus there exist $\theta \in S^1$ and $\lambda >0$ such that
\[
\phi^1(x) = e^{i\theta}\lambda^{-1}Q\left(\frac{x}{\lambda}\right).
\]
Finally, using the $\HR$ decoupling, constraint \eqref{constraint1} and $\|\phi^1\h = \|Q\h$ we have the strong convergence $\|r_n^1\h \to 0$ as $n \to \infty$. Therefore, choosing $n_0$ large enough we have
\[
\left\| f_{n_0} - \lambda_{n_0}^{-1}\phi^1(\cdot/\lambda_{n_0}) \right\|_{\dot{H}^2} = \| f_{n_0} - e^{i\theta}(\lambda \lambda_{n_0})^{-1}Q(\cdot/(\lambda \lambda_{n_0}))\|_{\dot H^2} < \ep_0
\]
contradicting \eqref{constraint2}.
\end{proof}

Using Lemma \ref{L:auxMod} combined with the Implicit Function Theorem we construct appropriate modulation parameters for solutions close to the orbit of the ground state. 

\begin{proposition}\label{P:ConstructMod}
Let $u: I \times \R^6 \to \C$ be a radial solution to \eqref{BNLS} with $E(u) = E(Q)$ and
\[
I_0 = \{ t\in I: \, d(u(t)) < \delta_0\}.
\]
For $\delta_0$ sufficiently small, there exists functions $\theta: I_0 \to \R / 2\pi \Z $, $\lambda: I_0 \to (0,+\infty)$ and $v:I_0 \to \HRC$ such that
\begin{align}\label{E:solutiondecom}
u(t,x) = e^{-i\theta(t)} \lambda(t)(Q(\lambda(t)x) + v(t,\lambda(t)x)).
\end{align}
The functions $\theta(t)$ and $\lambda(t)$ are such that
\begin{align}\label{E:OrtCond}
\langle v_1, \Lambda Q\rangle_{\dot{H}^2} = \langle v_2, Q\rangle_{\dot{H}^2} = 0
\end{align}
for all $t\in I_0$. Moreover, defining 
\[
\alpha(t) = \frac{(v_1(t),Q)_{\dot{H}^2}}{\|Q\h^2},
\]
and $h(t,x)$ such that $v(t,x) = \alpha(t)Q(x)+h(t,x)$ we have
\begin{equation}\label{ModEstm}
\|v(t)\h, |\alpha(t)|, \|h(t)\h \sim_{Q,\delta_0} d(u(t)) \quad and \quad |\dot{\alpha}|+|\dot{\theta}| + | \dot{\lambda}/\lambda | \lesssim_{Q,\delta_0} \lambda^{4}d(u)
\end{equation}
uniformly for $t\in I_0$.
\end{proposition}
\begin{proof}
We first note that from Lemma \ref{L:auxMod} we already have functions $\theta_0(t)$ and $\lambda_0(t)$ such that 
\[
\| u(t,x) - e^{-i\theta_0(t)}\lambda_0(t)Q(\lambda_0(t)x)\h = o_{\delta_0}(1).
\]
Now we define the functional 
\[
J(\theta,\lambda,h) \coloneqq (\langle e^{i\theta}\lambda^{-1} h(\lambda^{-1} \cdot), i Q \rangle_{\dot{H}^2},\langle  e^{i\theta}\lambda^{-1} h(\lambda^{-1} \cdot), \Lambda Q\rangle_{\dot{H}^2})
\]
and observe that $J(0,1,Q) = (0,0)$. A direct computation gives 
\[
\partial_\theta J (0,1,Q) = (\|Q\h^2,0) \quad and \quad \partial_{\lambda}J(0,1,Q) = (0, -\|\Lambda Q\h^2),
\]
and thus,
\[
\det \left[\frac{\partial J}{\partial(\theta,\lambda)}(0,1,Q)\right] \neq 0.
\]
Therefore, by the Implicit Function Theorem, there exist $0<\ep_1 \ll_{Q} 1$, and functions $\theta_1: B_{\ep_1}(Q) \to \R / 2\pi \Z$, $\lambda_1: B_{\ep_1}(Q) \to (0,+\infty)$ such that 
\[
|\theta_1(h)| + |\lambda_1(h)-1| \ll_{Q} 1 \quad and \quad J(\theta_1(h),\lambda_1(h),h) = (0,0) ,\,\, \, \forall h \in B_{\ep_1}(Q).
\]
Note that for $\delta_0$ sufficiently small, depending on $Q$, Lemma \ref{L:auxMod} guarantees that $e^{i\theta_0(t)}\lambda^{-1}_0(t)u(t,\lambda^{-1}_0(t) \cdot) \in B_{\ep_1}(Q)$ for all $t \in I_0$. Thus we can define
\[
\theta(t) = \theta_0(t) + \theta_1(e^{i\theta_0(t)}\lambda^{-1}_0(t)u(t,\lambda^{-1}_0(t) \cdot))
\]
and
\[
\lambda(t) = \lambda_0(t)\lambda_1(e^{i\theta_0(t)}\lambda^{-1}_0(t)u(t,\lambda^{-1}_0(t) \cdot))
\]
such that $J(\theta(t),\lambda(t), u(t)) = 0$ for all $t\in I_0$. The uniqueness and regularity of the functions $\lambda(t)$ and $\theta(t)$ follow from the Implicit Function Theorem once again. Moreover, defining
\[
v(t,x) = e^{i\theta(t)}\lambda^{-1}(t)u(t,\lambda^{-1}(t) x) -Q(x) =\alpha(t)Q(x) + h(t,x),
\]
the orthogonality conditions \eqref{E:OrtCond} holds by construction. Now we turn our attention to the proof of the bounds of the functions $\theta(t)$,$\lambda(t)$,$\alpha(t)$ and $h(t)$. Recall that with the choice of $\alpha(t)$, the function $h(t) \in G^\perp$. Thus we can write
\begin{align}\label{EQ:firstrelation}
\|v\|_{\dot{H}^2}^2 = \alpha^2\|Q\|_{\dot{H}^2}^2 + \|h\|_{\dot{H}^2}^2.
\end{align}
Since $Q$ satisfies \eqref{eliptica} and $h\in G^\perp$ we have 
\[
B(Q,h) = \frac{1}{2}(\Delta^2Q,h_1)_{L^2} -\frac{5}{2}(Q^5,h_1)_{L^2} = 0.
\]
Therefore,
\begin{align}\label{EQ:secondrelation}
    \Phi(v) = \Phi(\alpha Q + h) = \alpha^2\Phi(Q) +\Phi(h).
\end{align}
Since $Q$ is a critical point of the energy functional, for $\delta_0$ sufficiently small (which by construction implies $\|v\|_{\dot{H}^2}$ small), we have the following decomposition 
\begin{align*}
    E(Q+v) = E(Q) + \Phi(v) + O(\|v\|_{\dot{H}^2}^3).
\end{align*}
Thus, using \eqref{EQ:secondrelation} and $E(Q) = E(Q+v)$ we get
\begin{align}\label{EQ:thirdrelation}
0 = \alpha^2\Phi(Q) + \Phi(h) + O(\|v\|_{\dot{H}^2}^3).
\end{align}
Noticing that, by the coercivity in $G^\perp$, $\Phi(h) \sim_Q \|h\|_{\dot{H}^2}^2$. This, combined with the smallness of $\|v\|_{\dot{H}^2}$, and equations \eqref{EQ:firstrelation} and \eqref{EQ:thirdrelation} yields $|\alpha| \sim_{Q,\delta_0} \|h\|_{\dot{H}^2} \sim_{Q,\delta_0} \|v\|_{\dot{H}^2}$. Finally, we note that
\[
d(u) = \left|\|Q+v\|_{\dot{H}^2}^2 - \|Q\|_{\dot{H}^2}^2\right| = \left| 2\alpha\|Q\|_{\dot{H}^2}^2 + \|v\|_{\dot{H}^2}^2 \right|
\]
and then $d(u) \sim_{Q,\delta_0} |\alpha|.$ Now we are left with the bounds on the derivatives of the parameters $\lambda$, $\alpha$ and $\theta$. We first note that making use of the change of variable $y = \lambda(t)x$, and writing $U(t,y) = Q(y) + v(t,y)$ we have that $u(t,x) = e^{-i\theta(t)}\lambda(t)U(t,y)$.  Thus, defining $\beta = \frac{\dot{\lambda}}{\lambda}$ and using equation \eqref{BNLS} we get
\[
iU_t + i\beta\Lambda U + \dot{\theta}U -\lambda^4\Delta^2 U + \lambda^4|U|^4U = 0.
\]
Now, using $U = Q+v$, equation \eqref{eliptica} and 
\[
|Q+v|^4(Q+v) = Q^5 +K(v) -iR(v)
\]
(see Section \ref{Sec2}) we can write the equation for $v(t,y)$ as follows:
\[
i\partial_t v -\lambda^4L(v) - i\lambda^4R(v) + i\beta\Lambda (Q+v) + \dot{\theta}(Q+v) = 0.
\]
Writing $R(v)=R_1(v)+iR_2(v)$ and taking real and imaginary parts yields the following system.
\begin{align}\label{EQ:systemV}
\begin{cases}
\partial_t v_2 + \lambda^4L_+v_1 + \beta\Lambda v_2 -\dot{\theta}(Q+v_1) - \lambda^4R_2(v) = 0 \\
\partial_t v_1 -\lambda^4 L_- v_2 + \beta \Lambda(Q+v_1) + \dot{\theta}v_2 - \lambda^4R_1(v) = 0.
\end{cases}
\end{align}
Using the orthogonality conditions on $v$, taking the inner product $\dot{H}^2$ of the first equation on \eqref{EQ:systemV} with $Q$, integrating by parts (possible due to a standard regularization
argument) yields
\[
\dot{\theta}(Q+v_1,Q)_{\dot{H}^2} = -\beta (v_2,\Lambda Q)_{\dot{H}^2} + \lambda^4(L_+ v_1, Q^5)_{L^2} - \lambda^4 (R_2(v),Q^5)_{L^2}.
\]
Using the smallness of $v$ in $\dot{H}^2$, and Lemma \ref{L:estR}, the above equation gives the estimate
\begin{align}\label{EQ:firstEstimate}
|\dot{\theta}| \lesssim_{Q,\delta_0} (|\beta| + \lambda^4)\|v\|_{\dot{H}^2}.
\end{align}
Similarly, taking the inner product $\dot{H}^2$ of the second equation on \eqref{EQ:systemV} with $\Lambda Q$, integrating by parts yields
\[
\beta (\Lambda(Q+v_1),\Lambda Q)_{\dot{H}^2} = -\dot{\theta}(v_2,\Lambda Q)_{\dot{H}^2} + \lambda^4(L_- v_2, \Delta^2 \Lambda Q)_{L^2} + \lambda^4(R_1(v), \Delta^2 \Lambda Q)_{L^2}.
\]
Once again, using the smallness of $v$ in $\dot{H}^2$, Lemma \ref{L:estR} and that $\Lambda^2 Q \in \dot{H}^2$, $\Delta^2\Lambda Q \in H^2$ we get
\begin{align}\label{EQ:secondEstimate}
|\beta| \lesssim_{Q,\delta_0} (|\dot{\theta}| + \lambda^4)\|v\|_{\dot{H}^2}.
\end{align}
Summing up \eqref{EQ:firstEstimate} and \eqref{EQ:secondEstimate}, and using once again the smallness of $\|v\|_{\dot{H}^2}$ we get the first result 
\begin{align}\label{EQ:partialresult}
|\dot{\theta}| + |\beta| \lesssim_{Q,\delta_0} \lambda^4\|v\|_{\dot{H}^2}.
\end{align}
Finally, we need to include the estimate on $|\dot{\alpha}|$ on \eqref{EQ:partialresult}. To this end, we recall that from the definition of $\alpha(t)$ and \eqref{eliptica} one can write
\[
\alpha(t) \|Q\h^2 = \int_{\R^6}v_1(t,x)Q^5(x)dx.
\]
Differentiating in time and using \eqref{EQ:systemV} we get
\begin{align*}
\dot{\alpha}(t) \|Q\h^2 = &-\beta \int_{\R^6} \Lambda(Q+v_1)Q^5 -\dot{\theta}\int_{\R^6} v_2 Q^5 \\
&+ \lambda^4(L_- v_2,Q^5)_{L^2} +\lambda^4(R_1(v),Q^5)_{L^2}.
\end{align*}
Note that, since $Q,v_1\perp_{\dot{H}^2} \Lambda Q$ and $v_2 \perp_{\dot{H}^2} Q$ and $\Delta^2Q = Q^5$, the first two terms vanishes. Therefore, by the same estimates as before, and using the smallness of $\|v\|_{\dot{H}^2}$ we get
\[
|\dot{\alpha}(t)| \lesssim_{Q,\delta_0} \lambda^4 \|v\h.
\]
Combining this estimate with \eqref{EQ:partialresult} and $\|v\h \sim _{Q,\delta_0}d(u)$ we conclude the result.
\end{proof}

\section{\texorpdfstring{Localized virial estimates}{Localized virial estimates}}\label{S:Virial}

Let $\varphi$ be a smooth radial function satisfying $\varphi(r)=r^2$ for $r\leq1$, constant for $r\geq2$, and chosen so that $\varphi''\leq2$ and $\varphi'/r\leq2$. For $R>0$, set $\varphi_R(x)=R^2\varphi(|x|/R)$. Note that $|D^m\varphi_R|\lesssim R^{2-m}$ for every derivative of order $m$, and $\operatorname{supp}D^m\varphi_R\subset\{R\leq|x|\leq2R\}$ if $m\geq3$. For a radial solution $u$ of \eqref{BNLS}, define
\begin{equation}\label{VR-definition-detailed}
 V_R(t):=2\operatorname{Im}\int \overline{u(t,x)}\,\nabla\varphi_R(x)\cdot\nabla u(t,x)\,dx.
\end{equation}
The computations in \cite[Section 3]{BL17} give the localized virial identity
\begin{equation}\label{eq:virialidentity}
 V_R'(t)=16\normp{u(t)}^2-16\norm{u(t)}{6}^6+\mathcal E_R(u(t)),
\end{equation}
where $\mathcal E_R=E^1_R+E^2_R+E^3_R$ and
\begin{align*}
 E^1_R(u)&=-8\int\left(2-\partial_r^2\varphi_R\right)|\partial_r^2u|^2\,dx-40\int\left(2-\frac{\partial_r\varphi_R}{r}\right)\frac{|\partial_ru|^2}{r^2}\,dx,\\
 E^2_R(u)&=-4\int\partial_r^2(\Delta\varphi_R)|\partial_ru|^2\,dx-2\int\Delta^2\varphi_R|\partial_ru|^2\,dx+\int\Delta^3\varphi_R|u|^2\,dx,\\
 E^3_R(u)&=\frac43\int(12-\Delta\varphi_R)|u|^6\,dx.
\end{align*}
The identity is stated in \cite{BL17} for $H^2$ solutions. By the Hardy inequalities
\begin{equation}\label{eq:Hardy}
\int\frac{|f|^2}{|x|^4}\,dx+\int\frac{|\nabla f|^2}{|x|^2}\,dx\lesssim\normp{f}^2,\qquad f\in\HR,
\end{equation}
both $V_R$ and $\mathcal E_R$ are continuous on radial functions in $\HR$, and an approximation argument shows that \eqref{eq:virialidentity} holds for every radial $\dot H^2$ solution.

Recall the Pohozaev identities
\begin{equation}\label{eq:pohozaev}
 \normp{Q}^2=\norm{Q}{6}^6,
 \qquad
 E(Q)=\frac13\normp{Q}^2.
\end{equation}
If $E(u)=E(Q)$, then $\norm{u}{6}^6=3\normp{u}^2-2\normp{Q}^2$, and \eqref{eq:virialidentity} becomes
\begin{equation}\label{eq:virialthreshold}
 V_R'(t)=32\left(\normp{Q}^2-\normp{u(t)}^2\right)+\mathcal E_R(u(t)).
\end{equation}
Since $Q$ is real-valued, $V_R\equiv0$ for the stationary solution $u(t,x)=Q(x)$, and \eqref{eq:virialthreshold} gives
\begin{equation}\label{eq:EQzero}
 \mathcal E_R(Q)=0,\qquad\text{for every } R>0.
\end{equation}

Throughout this section, $u$ is a radial solution to \eqref{BNLS} with $E(u)=E(Q)$, we write $d(t):=d(u(t))$, and $\delta_0$, $\theta(t)$, $\lambda(t)$ and $v(t)$ are given by Proposition \ref{P:ConstructMod}. From \eqref{groundstate}, we have
\begin{equation}\label{eq:Qtails}
 Q(x)\lesssim |x|^{-2},\qquad
 |\nabla Q(x)|\lesssim |x|^{-3},\qquad
 |\nabla^2Q(x)|\lesssim |x|^{-4}.
\end{equation}

The two virial estimates used in Sections \ref{S:below} and \ref{S:above} are the following.

\begin{lemma}\label{L:VRbound}
There exists $c>0$, independent of $R$ and $t$, such that
\begin{equation}\label{eq:VRbound}
 |V_R(t)|\leq cR^4d(t),\qquad\text{for all } R>0.
\end{equation}
\end{lemma}

\begin{proof}
Assume first that $d(t)\geq\delta_0$. Since $\nabla\varphi_R$ is supported in $\{|x|\leq2R\}$ and $|\nabla\varphi_R|\lesssim R$, the Hardy inequalities \eqref{eq:Hardy} yield
\[
|V_R(t)|\lesssim R\int_{|x|\leq2R}|u||\nabla u|\,dx\lesssim R^4\int\frac{|u|}{|x|^2}\frac{|\nabla u|}{|x|}\,dx\lesssim R^4\normp{u}^2\leq\left(1+\frac{\normp{Q}^2}{\delta_0}\right)R^4d(t),
\]
where we used $\normp{u}^2\leq\normp{Q}^2+d(t)$.

Now assume $d(t)<\delta_0$, so that the modulation decomposition \eqref{E:solutiondecom} is available, and set $w(y)=e^{i\theta(t)}\lambda(t)^{-1}u(t,y/\lambda(t))=Q(y)+v(t,y)$. Changing variables $y=\lambda x$, we obtain
\[
V_R(t)=2R\lambda^{-3}\operatorname{Im}\int \overline{w}\,\nabla w\cdot\nabla\varphi\left(\frac{y}{\lambda R}\right)dy,
\]
where the integrand is supported in $|y|\leq2\lambda R$ and $|\nabla\varphi|\lesssim1$. Since $Q$ is real,
\[
\operatorname{Im}\left(\overline{w}\nabla w\right)=\operatorname{Im}\left(Q\nabla v+\overline{v}\nabla Q+\overline{v}\nabla v\right).
\]
Moreover, for arbitrary $f,g\in\HR$, the Hardy inequalities give
\[
\int_{|y|\leq 2\lambda R}|f||\nabla g|\,dy\lesssim (\lambda R)^3\int\frac{|f|}{|y|^2}\frac{|\nabla g|}{|y|}\,dy\lesssim (\lambda R)^3\normp{f}\normp{g}.
\]
Since $\normp{v}\lesssim d(t)\leq\delta_0$ by \eqref{ModEstm}, we conclude that $|V_R(t)|\lesssim R\lambda^{-3}(\lambda R)^3(d(t)+d(t)^2)\lesssim R^4d(t)$.
\end{proof}

\begin{lemma}\label{L:errornear}
There exists $C>0$ such that, if $d(t)<\delta_0$ and $\lambda(t)R\geq1$, then
\begin{equation}\label{eq:errordifference}
 |\mathcal E_R(u(t))|\leq C\left((\lambda(t) R)^{-1}+d(t)\right)d(t).
\end{equation}
\end{lemma}

\begin{proof}
Write $\lambda=\lambda(t)$, $v=v(t)$ and $L=\lambda R\geq1$. Since, for every derivative of order $m$,
\begin{equation}\label{eq:cutoffscaling}
 D^m\varphi_R(\lambda^{-1}y)=\lambda^{m-2}D^m\varphi_{\lambda R}(y),
\end{equation}
the powers of $\lambda$ cancel in each term $E^j_R$. Using also the phase invariance of $\mathcal E_R$ and \eqref{eq:EQzero}, we obtain
\[
\mathcal E_R(u(t))=\mathcal E_L(Q+v)-\mathcal E_L(Q).
\]
From \eqref{eq:Qtails}, we have
\[
\norm{\nabla^2Q}{L^2(|x|\geq L)}+\norm{\nabla Q/|x|}{L^2(|x|\geq L)}+\norm{Q}{L^6(|x|\geq L)}\lesssim L^{-1},
\]
and
\[
\norm{\nabla Q}{L^2(L\leq|x|\leq2L)}\lesssim1,\qquad\norm{Q}{L^2(|x|\leq2L)}\lesssim L.
\]
We also recall that $\normp{v}\lesssim d(t)$ by \eqref{ModEstm}.

For the first error term, we recall that $2-\partial_r^2\varphi_L$ and $2-\frac1r\partial_r\varphi_L$ are bounded and vanish for $|x|\leq L$, and use \eqref{eq:Hardy} to get
\begin{align*}
|E^1_L(Q+v)-E^1_L(Q)|&\lesssim\norm{\nabla^2Q}{L^2(|x|\geq L)}\normp{v}+\normp{v}^2+\norm{\nabla Q/|x|}{L^2(|x|\geq L)}\norm{\nabla v/|x|}{2}+\norm{\nabla v/|x|}{2}^2\\
&\lesssim L^{-1}d(t)+d(t)^2.
\end{align*}
For the second error term, the coefficients are supported in $\{L\leq|x|\leq2L\}$ and $|D^m\varphi_L|\lesssim L^{2-m}$, so
\begin{align*}
 |E^2_L(Q+v)-E^2_L(Q)|&\lesssim L^{-2}\norm{\nabla Q}{L^2(L\leq|x|\leq2L)}\norm{\nabla v}{L^2(L\leq|x|\leq2L)}+L^{-2}\norm{\nabla v}{L^2(L\leq|x|\leq2L)}^2\\
 &\quad+L^{-4}\norm{Q}{L^2(|x|\leq2L)}\norm{v}{L^2(L\leq|x|\leq2L)}+L^{-4}\norm{v}{L^2(L\leq|x|\leq2L)}^2\\
 &\lesssim L^{-1}\norm{\nabla v/|x|}{2}+\norm{\nabla v/|x|}{2}^2+L^{-1}\norm{v/|x|^2}{2}+\norm{v/|x|^2}{2}^2\\
 &\lesssim L^{-1}d(t)+d(t)^2.
\end{align*}
Finally, since $12-\Delta\varphi_L$ is bounded and vanishes for $|x|\leq L$, expanding $|Q+v|^6-|Q|^6$ and using H\"older's inequality, we have
\[
|E^3_L(Q+v)-E^3_L(Q)|\lesssim\sum_{j=1}^6\norm{Q}{L^6(|x|\geq L)}^{6-j}\norm{v}{6}^j\lesssim L^{-1}d(t)+d(t)^2,
\]
where we also used the Sobolev inequality $\norm{v}{6}\lesssim\normp{v}\lesssim d(t)\leq\delta_0$. Collecting these three estimates, we obtain \eqref{eq:errordifference}.
\end{proof}

\section{Convergence to the standing wave below the ground state}\label{S:below}
	In this section, we consider solutions such that 
	\begin{equation} \label{eq7.1}
		E(u_0) = E(Q) \quad \text{and} \quad \| u_0\|_{\dot{H}^2} < \|Q\|_{\dot{H}^2}.
	\end{equation}
	
	\begin{definition} \label{def7.1}
		A radial solution $u$ to \eqref{BNLS} with lifespan $I$ is said to be compact modulo scaling on $I$ with scale $\lambda$ if there exist functions  $\lambda : I \rightarrow \mathbb{R}_+^*$ and $C : \mathbb{R}_+^* \rightarrow \mathbb{R}_+^*$ such that for all $t \in I$ and all $\eta > 0$
		\[
		\int_{\{|x| \geq C(\eta)/\lambda(t)\}} |\Delta u(t,x)|^2 +\frac{|\nabla u(t,x)|^2}{|x|^2} + \frac{|u(t,x)|^2}{|x|^4} +|u(t,x)|^6\, dx
        \leq \eta
		\]
		and
		\[
		\int_{|\xi| \geq C(\eta)\lambda(t)} |\xi|^4 |\hat{u}(\xi, t)|^2 \, d\xi \leq \eta.
		\]
	\end{definition}
	
	\begin{remark} \label{rem7.2}	By Arzelà-Ascoli's theorem, compactness modulo scaling is equivalent to the set 
			\[ K=\{\lambda(t)^{-1}u(t, \cdot/\lambda(t)) : t \in I\} \]
			being precompact in $\dot{H}^2$.
	\end{remark}


\begin{proposition}[Radial linear profile decomposition, {\cite[Theorem 5.1 and Remark 5.2]{MXZ}}]\label{P:MXZprofile}
Fix $d\geq 5$ and let $\{u_n\}_{n\geq 1}$ be a
radial, bounded sequence in $\dot{H}^2_x(\mathbb{R}^d)$.
Then, after passing to a subsequence if necessary, there exist
a sequence of profiles
$\{\phi^j\}_{j\geq 1}\subset\dot{H}^2_x(\mathbb{R}^d)$, and
sequences of parameters
\[
\tau_n^j\in\mathbb{R},\qquad\theta_n^j\in\mathbb{R}/(2\pi\mathbb{Z}),
\qquad \lambda_n^j>0,
\]
such that we have the decomposition
\begin{equation}
u_n(x)
=
\sum_{j=1}^J
\frac{e^{i\theta_n^j}}{(\lambda_n^j)^{\frac{d-4}{2}}}
\left(e^{i\tau_n^j\Delta^2}\phi^j\right)
\left(\frac{x}{\lambda_n^j}\right)
+w_n^J(x),
\end{equation}
for all $J\geq 1$. Here
$w_n^J\in\dot{H}^2_x(\mathbb{R}^d)$ obeys
\begin{equation}
\lim_{J\to\infty}\limsup_{n\to\infty}
\left\|e^{it\Delta^2}w_n^J
\right\|_{L^{\frac{2(d+4)}{d-4}}_{t,x}
(\mathbb{R}\times\mathbb{R}^d)}
=0,
\label{5.2_MXZ}
\end{equation}
and, for any $j\neq j'$,
\begin{equation}
\lim_{n\to\infty}
\left(
\frac{\lambda_n^j}{\lambda_n^{j'}}
+\frac{\lambda_n^{j'}}{\lambda_n^j}
+\frac{
\left|\tau_n^j(\lambda_n^j)^4
-\tau_n^{j'}(\lambda_n^{j'})^4\right|
}{
(\lambda_n^j)^2(\lambda_n^{j'})^2
}
\right)
=+\infty.
\label{5.3_MXZ}
\end{equation}
We also have, for any $J\geq 1$, the kinetic energy
decoupling property
\begin{equation}
\lim_{n\to\infty}
\left(
\|\Delta u_n\|_2^2
-\sum_{j=1}^J\|\Delta\phi^j\|_2^2
-\|\Delta w_n^J\|_2^2
\right)=0.
\label{5.4_MXZ}
\end{equation}
Moreover, for any $(q,r)$ with $q\neq 2$ such that
\[
\frac{4}{q}+\frac{d}{r}=\frac{d}{2}-2,
\]
we have
\begin{equation}
\lim_{J\to\infty}\limsup_{n\to\infty}
\left\|e^{it\Delta^2}w_n^J
\right\|_{L_t^qL_x^r(\mathbb{R}\times\mathbb{R}^d)}
=0,
\end{equation}
and, for any $(a,b)$, with $a\neq 2$ such that
\[
\frac{4}{a}+\frac{d}{b}=\frac{d}{2}-1,
\]
we have
\begin{equation}
\lim_{J\to\infty}\limsup_{n\to\infty}
\left\|\nabla e^{it\Delta^2}w_n^J
\right\|_{L_t^aL_x^b(\mathbb{R}\times\mathbb{R}^d)}
=0,
\end{equation}

\end{proposition}

    \begin{proposition} \label{prop7.4}
		Let $u$ be a radial solution to \eqref{BNLS} and $I = (T_-, T_+)$ be its maximal interval of existence. If $u$ satisfies \eqref{eq7.1}, then $I = \mathbb{R}$. Furthermore, if 
		\begin{equation} \label{eq7.2}
			\int_{0}^{+\infty} \int_{\mathbb{R}^{6}} |u(t,x)|^{10} \, dx \, dt = +\infty,
		\end{equation}
		then $u$ is compact modulo scaling with scale $\lambda$ on $[0, +\infty)$. The analogous claim holds backward in time.
Moreover, after decreasing $\delta_0$ if necessary, and modifying the scale function (changing the function $C$ accordingly), we may take $\lambda$ to coincide with the modulation parameter given by Proposition \ref{P:ConstructMod} whenever $d(u(t))<\delta_0$, and such that
\begin{equation}\label{eq:derivative_compactness_scaling}
\left|\tfrac{1}{\lambda^4(t_1)}-\tfrac{1}{\lambda^4(t_2)}\right|\lesssim \int_{t_1}^{t_2}d(u(s))\,ds\quad \text{for all}\quad t_2>t_1\geq0
\end{equation}
and     \begin{equation}\label{eq:divergence_lambda}
            \lim_{t\to +\infty} t\lambda^4(t) = +\infty.
        \end{equation}
	\end{proposition}
	
\begin{proof}
The proof of this theorem is mostly contained in \cite{MXZ} and \cite{CRITICAL}, and we provide a brief outline of the argument. 

The first part of the proof follows the concentration-compactness roadmap via a profile decomposition framework adapted to the energy-space bounded sequence. We start by letting $\{t_n\}$ be an arbitrary sequence of times such that $t_n \nearrow T_+$. Since $\{u(t_n)\}$ is bounded in $\dot{H}^2(\R^6)$, we apply the linear profile decomposition of Proposition \ref{P:MXZprofile} to extract bubbles up to the symmetries of the equation:
\[
u(t_n)
=
\sum_{j=1}^J
\frac{e^{i\theta_n^j}}{(\lambda_n^j)^{\frac{d-4}{2}}}
\left(e^{i\tau_n^j\Delta^2}\phi^j\right)
\left(\frac{\cdot}{\lambda_n^j}\right)
+w_n^J,
\]
where $\phi^j$ are fixed profiles, and $(\tau_n^j, \theta_n^j, \lambda_n^j) \in \R \times \mathbb{R}/(2\pi\mathbb{Z}) \times \R_{>0}$ are time, phase and scaling parameters, respectively, satisfying the asymptotic orthogonality condition \eqref{5.3_MXZ}. There are three possible scenarios: (i) vanishing (i.e. $J=0$), (ii) dichotomy (i.e. $J\geq 2$), and (iii) compactness (i.e. $J=1$).

The cases (i) and (ii) are ruled out by \cite[Proposition 6.2 and Lemma 6.3]{MXZ} and the energy decoupling \cite[Lemma 6.4]{MXZ} respectively. Therefore, the only remaining option is case (iii), which implies
\[
u(t_n)
=
\frac{e^{i\theta_n}}{(\lambda_n)^{\frac{d-4}{2}}}
\left(e^{i\tau_n\Delta^2}\phi\right)
\left(\frac{\cdot}{\lambda_n}\right)
+w_n,
\]
Since $\R/(2\pi\Z)$ is compact, we can assume $\theta_n \equiv 0$. The energy decoupling also implies that $w_n\rightarrow 0$ in $\dot{H}^2$. The last step is to verify that the parameters $\tau_n$ do not diverge. But, if $\tau_n \to \pm\infty$, comparing the non-linear evolution to its linear counterpart $e^{-i(t-\tau_n)\Delta^2}\phi$ via long-time perturbation implies the full solution scatters, resulting in a contradiction. Therefore, since $\tau_n \equiv 0$, the profile decomposition reduces to $u(t_n) = {(\lambda_n)^{-\frac{d-4}{2}}}\phi^1(\cdot/\lambda_n) + w_n$, with $w_n \to 0$ strongly in $\dot H^2$. Thus, $\lambda_n^{\frac{d-4}{2}}u(t_n,\lambda_n \cdot ) \to \phi^1$ strongly in $\dot{H}^2$, which guarantees the claimed pre-compactness of the orbit under scaling.

To rule out finite-time blow-up, we recall the blow-up criterion \cite[Corollary 4.10]{MXZ}, which states that $$\lim_{t\nearrow T_+} \lambda(t) = +\infty$$ if $T_+ <\infty$. By the compactness modulo scaling, this implies, for every $R>0$, all $\eta>0$ and all $t$ such that $R \lambda (t) >C(\eta)$,
\begin{align}
    \int_{\{|x|\leq R\}} |u(t,x)|^2 \, dx &\leq \int _{\{|x|\leq C(\eta)/\lambda(t)\}} |u(t,x)|^2\, dx + R^4\int _{\{C(\eta)/\lambda(t)\leq|x|\leq R\}} \frac{|u(t,\,x)|^2}{|x|^4}\, dx \\
    &\lesssim C(\eta)^4\lambda(t)^{-4}\|u(t)\|_{L^6_x}^{2}+ R^4 \,\eta.
\end{align}
Therefore, if $\phi$ is a smooth cutoff for the unit ball, differentiating the localized mass and using the Hardy inequalities, we obtain
\begin{equation}
    \int_{\{|x|\leq R\}} \phi(x/R)|u(t_1,x)|^2 \lesssim \int_{\{|x|\leq R\}} \phi(x/R)|u(t_2,x)|^2 +|t_2-t_1|.
\end{equation}
Making $t_2 \nearrow T_+$, $\eta \searrow 0$ and $R \to +
\infty$, in this order, we conclude that for any $0\leq t_1<T_+$
\begin{equation}
    \int_{\R^6} |u(t_1,x)|^2 \, dx\lesssim |T_+-t_1|.
\end{equation}
By mass conservation, this implies $u \equiv 0$\, which contradicts $E(u)=E(Q)>0$.
We can assume that $\lambda$ is continuous. The choice of $\lambda$ satisfying \eqref{eq:derivative_compactness_scaling} and coinciding with the modulation parameter is done very similarly to \cite[Lemma 9.3]{CRITICAL}, and the limit \eqref{eq:divergence_lambda} follows from energy conservation if one considers solutions of the form
$$ 
v^t(s,x) = \lambda(t)^{-1}u(t+s/\lambda^4(t),x/\lambda(t)),
$$
which satisfy, as $t_n \to +\infty$, if $t_n\lambda^4(t_n)$ is bounded,
$$
v^{t_n}(-t_n \lambda^4(t_n),\cdot) = \lambda(t_n)^{-1}u_0(\cdot/\lambda(t_n))\rightharpoonup 0 \quad\text{weakly in } \dot H^2.
$$
and observes that
$\{v^t(0,\cdot)\}_{t\geq0} = \{\lambda(t)^{-1}u(t,\cdot/\lambda(t))\}_{t\geq 0}$ is precompact in $\dot H^2$. This finishes the proof.
\end{proof}
We are now ready to prove the following:
\begin{proposition}[Modulated virial]\label{ModVir}
Let $u$ be a radial solution to \eqref{BNLS} satisfying \eqref{eq7.1}. Assume that $u$ is compact modulo scaling with scale $\lambda$ on $[0,+\infty)$. Assume also that $\lambda$ coincides with the modulation parameter given by Proposition \ref{P:ConstructMod} whenever $d(u(t))<\delta_0$. Then, for all $t_2>t_1\geq0$,
\begin{equation}\label{eq:modulated_virial}
    \int_{t_1}^{t_2} d(u(s)) \,ds \lesssim \sup_{t \in [t_1,t_2]}\tfrac{1}{\lambda^4(t)} \left[d(u(t_1)) + d(u(t_2))\right],
\end{equation}
where the implicit constant depends only on the set $K$ in Remark \ref{rem7.2}.
\end{proposition}

\begin{proof}
The argument follows the proof of \cite[Lemma 6.5]{Liu2024arxiv}, with the modifications needed in the biharmonic setting. We write $d(t):=d(u(t))$. Since $E(u)=E(Q)$ and $\normp{u_0}<\normp{Q}$, the variational characterization of $Q$ gives $\normp{u(t)}<\normp{Q}$ for all $t\geq0$, and therefore
\[
d(t)=\normp{Q}^2-\normp{u(t)}^2>0.
\]

We first note that estimate \eqref{eq:modulated_virial} is invariant under the scaling symmetry of \eqref{BNLS}, so we may normalize the scale function. Fix $t_2>t_1\geq0$ and let $\mu_0:=\inf_{[t_1,t_2]}\lambda>0$. The function $$\tilde u(t,x)=\mu_0^{-1}u(\mu_0^{-4}t,x/\mu_0)$$ is also a radial solution to \eqref{BNLS} with $E(\tilde u)=E(Q)$ and $d(\tilde u(t))=d(u(\mu_0^{-4}t))$. Moreover, it is precompact modulo scaling with scale function $\tilde\lambda(t)=\lambda(\mu_0^{-4}t)/\mu_0$ and with the same set $K$, and $\tilde\lambda$ is still the modulation parameter of $\tilde u$ whenever $d(\tilde u(t))<\delta_0$. Hence, it suffices to prove that
\begin{equation}\label{eq:reduced}
    \int_{a}^{b}d(t)\,dt\leq c\left[d(a)+d(b)\right]\quad\mbox{whenever}\quad \lambda(t)\geq1\ \mbox{ for all }\ t\in[a,b].
\end{equation}

Recall the functional $V_R$ defined in \eqref{VR-definition-detailed}. By Lemma~\ref{L:VRbound}, there exists $c>0$, independent of $R$ and $t$, such that
\begin{equation}\label{eq:VRbound_below}
    |V_R(t)|\leq c R^4 d(t),
\end{equation}
and, by \eqref{eq:virialthreshold},
\begin{equation}\label{eq:viriald_below}
    V_R'(t)=32\,d(t)+\ER(u(t)).
\end{equation}

\textbf{Estimate for the error term.}
Fix $0<\delta_1<\delta_0$, to be chosen small. By the support properties of $\varphi_R$, we have
\begin{equation}\label{eq:ERtail}
    |\ER(u)|\lesssim \int_{|x|\geq R}\left(|\Delta u|^2+\frac{|\nabla u|^2}{|x|^2}+\frac{|u|^2}{|x|^4}+|u|^6\right)dx.
\end{equation}

Using the compactness of $K$, for every $\varepsilon>0$ there exists $R_\varepsilon>0$ such that
\begin{equation}\label{eq:uniformtails}
   \sup_{t\geq 0}\int_{|x|\geq R_{\varepsilon}/\lambda(t)}\left(|\Delta u(t)|^2+\frac{|\nabla u(t)|^2}{|x|^2}+\frac{|u(t)|^2}{|x|^4}+|u(t)|^6\right)dx <\varepsilon.
\end{equation} Since $\lambda(t)\geq1$ on $[a,b]$ and the right-hand side of \eqref{eq:ERtail} is nonincreasing in $R$, we deduce from \eqref{eq:ERtail} and \eqref{eq:uniformtails} that, if $d(t)\geq\delta_1$ and $R\geq R_\varepsilon$,
\begin{equation}\label{eq:erroraway_below}
    |\ER(u(t))|\lesssim\varepsilon\leq\frac{\varepsilon}{\delta_1}\,d(t),\quad t\in[a,b].
\end{equation}

Assume now that $d(t)<\delta_1$. Since $\lambda(t)$ is the modulation parameter on the set $\{d(t)<\delta_1\}$ and $\lambda(t)\geq1$, we have $\lambda R\geq R\geq1$ whenever $R\geq1$, and Lemma~\ref{L:errornear} gives
\begin{equation}\label{eq:errornear_final}
    |\ER(u(t))|\lesssim\left(R^{-1}+\delta_1\right)d(t),\quad\mbox{if}\quad d(t)<\delta_1,\ R\geq1.
\end{equation}
\textbf{Conclusion.}
Collecting \eqref{eq:erroraway_below} and \eqref{eq:errornear_final} gives
\begin{equation}
|\ER(u(t))|\lesssim\left(\frac{\varepsilon}{\delta_1}+\frac1 R+\delta_1\right)\,d(t),
\end{equation}
First choosing $\delta_1<\delta_0$ small, then $\varepsilon$ small, and finally $R$ large, we have
\[
|\ER(u(t))|\leq16\,d(t)\quad\mbox{for all}\quad t\in[a,b],
\]
so by \eqref{eq:viriald_below} we obtain $V_R'(t)\geq16\,d(t)$ on $[a,b]$. Integrating on $[a,b]$ and using \eqref{eq:VRbound_below} we conclude
\[
16\int_a^bd(t)\,dt\leq V_R(b)-V_R(a)\leq|V_R(b)|+|V_R(a)|\leq cR^4\left(d(a)+d(b)\right).
\]
which finishes the proof of \eqref{eq:reduced} and of the proposition.
\end{proof}

\begin{proposition}\label{prop:convergence-below-detailed}
Let $u$ be a radial solution to \eqref{BNLS} defined for all $t\in[0,+\infty)$, such that \eqref{eq7.1} and $\|u\|_{L^{10}_{t,x}([0,T_+)\times \R^{6})} = +\infty$ hold. Then $T_+=+\infty$ and there exist $\theta_\infty\in\mathbb{R}/(2\pi\mathbb{Z})$, $\lambda_\infty>0$, and a constant
$c>0$ such that
\begin{equation}\label{convergence-below-detailed}
 \left\|u(t)-e^{-i\theta_\infty}\lambda_\infty Q(\lambda_\infty\cdot)\right\|_{\dot H^2}
 \lesssim e^{-ct},\qquad\text{for all }t\geq0.
\end{equation}
\end{proposition}

\begin{proof}

By Proposition \ref{prop7.4}, we may take the scale function $\lambda(t)$, modified as in that proposition, so that for all $t \in [0,T_+)$ and all $\eta > 0$,
		\[
		\int_{\{|x| \geq C(\eta)/\lambda(t)\}} |\Delta u(t,x)|^2 \, dx \leq \eta
		\]
		and
		\[
		\int_{|\xi| \geq C(\eta)\lambda(t)} |\xi|^4 |\hat{u}(\xi, t)|^2 \, d\xi \leq \eta.
		\]
Moreover, by this choice of $\lambda$, 
	\begin{equation}\label{invlambda2}
	\left|\tfrac{1}{\lambda^4(t_1)}-\tfrac{1}{\lambda^4(t_2)}\right|\lesssim \int_{t_1}^{t_2}d(u(s))\,ds\quad \text{for all}\quad  t_2>t_1>0.
\end{equation}
and $\lambda$ coincides with the modulation parameter whenever $d(u(t))<\delta_0$.

Using Proposition \ref{ModVir}, \eqref{eq:divergence_lambda}, and $d(u)\lesssim 1$ we conclude that
\begin{equation}
    \frac{1}{n}\int_n^{2n}d(u(t))\, dt \lesssim \left(\sup_{t\in [n,2n]} \frac{1}{t \lambda^4(t)} \right) \to 0,
\end{equation}
as $n \to +\infty$, which guarantees the existence of a time sequence $t_n \to +\infty$ such that $d(u(t_n)) \to 0$.

For such sequence, if $t_n \leq t \leq t_m$, by \eqref{invlambda2} and \eqref{eq:modulated_virial}, we have
\begin{equation}
    	\bigl|\tfrac{1}{\lambda^4(t)}  - \tfrac{1}{\lambda^4(t_n)}\bigr|  \lesssim \int_{t_{n}}^{t_m} d(u(s))\, ds \lesssim \sup_{\tau \in [t_{n},t_m]}\tfrac{1}{\lambda^4(\tau)} (d(u(t_{n})) + d(u(t_m))),
\end{equation}
which implies, by making $m \to \infty$,

\begin{equation}
\sup_{t \in [t_{n},\infty)}\tfrac{1}{\lambda^4(t)}(1-o_n(1))\lesssim \tfrac{1}{\lambda^4(t_n)},
\end{equation}
that is, if $n$ is large enough, then
\begin{equation}\label{eq:inf_lambda_positive}
    \inf_{t \in [0,+\infty)} \lambda(t) \gtrsim \inf_{t \in [0,t_n]} \lambda(t) >0.
\end{equation}
This means we can upgrade \eqref{eq:modulated_virial} to
\begin{equation} \label{E:limitControlDistance}
     \int_{t}^{t_m} d(u(s)) \,ds \lesssim d(u(t)) + d(u(t_m))\quad \text{for all} \quad t \leq t_m.
\end{equation}
After making $m \to \infty$, Gronwall guarantees a constant $c>0$ such that
\begin{equation}\label{eq:exponential_decay_delta}
    \displaystyle\int_t^{\infty} d(u(s)) \, ds \lesssim e^{-ct}.
\end{equation}
Finally, we can show that $\lambda$ is bounded above. Indeed, by \eqref{eq:exponential_decay_delta}, the quantity $1/\lambda^4(t)$ has a limit $1/\lambda_\infty^4 \in [0,+\infty)$ as $t \to +\infty$. If such limit is zero, for $t_n\leq t \leq t_m$, by \eqref{invlambda2},
\begin{equation}
    \left|\tfrac{1}{\lambda^4(t)}-\tfrac{1}{\lambda^4(t_m)}\right|\lesssim \int_{t_n}^{t_m}d(u(s))\,ds \lesssim\sup_{\tau \in [t_{n},t_m]}\tfrac{1}{\lambda^4(\tau)}( d(u(t_m))+d(u(t_n))).
\end{equation}
By making $m \to +\infty$ and taking $n$ sufficiently large, we get
\begin{equation}
    \sup_{t \in [t_n,+\infty)} \frac{1}{\lambda^4(t)} (1-o_n(1)) \lesssim \lim_{m \to +\infty} \frac{1}{\lambda^4(t_m)} = 0,
\end{equation}
which is a contradiction. Therefore, $\lambda \sim 1$. 
It remains to show that $d(u(t)) \to 0$ as $t \to +\infty$. Indeed, for any $t$ such that $[t_n,t]\subset I_0$, by the modulation theory,
\begin{equation}
|\alpha(t)-\alpha(t_n)| \lesssim \int_{t_n}^{+\infty}d(u(s))\,ds \lesssim e^{-ct_n},
\end{equation}
which implies
\begin{equation}
    |\alpha(t)|\lesssim d(u(t_n)) + e^{-ct_n},
\end{equation}
so that, if $n_0$ is large enough, $[t_{n_0},+\infty) \subset I_0$. Finally, for all $t\geq t_{n_0}$,
\begin{equation}
    d(u(t)) \lesssim |\alpha(t)| \lesssim \int_{t}^{+\infty}d(u(s))\,ds \lesssim e^{-ct}, 
\end{equation}
together with
\begin{equation}
    \int_t^{+\infty}\left(|\theta'(s)|+|\lambda'(s)|\right) ds \lesssim \int_{t}^{+\infty}d(u(s))\,ds \lesssim e^{-ct}, 
\end{equation}
where we used $\lambda\sim1$, which shows the existence of $\theta_\infty$ and $\lambda_\infty$ and finishes the proof.
\end{proof}
	\section{Convergence to the standing wave above the ground state}\label{S:above}

We consider a radial solution of \eqref{BNLS} satisfying 
\begin{equation}\label{eq:threshold-ass}
 E(u_0)=E(Q),\qquad \normp{u_0}>\normp{ Q}.
\end{equation}
Recall that the ground state $Q$ satisfies the Pohozaev identities \eqref{eq:pohozaev}, which implies that the distance to the kinetic threshold is
\begin{equation}\label{eq:defd}
 d(t)=\normp{u(t)}^2-\normp{Q}^2>0\qquad\text{for all }t\geq0.
\end{equation}
Indeed, if $d(t_*)=0$ at some time, then $u(t_*)$ is an optimizer for the sharp critical Sobolev inequality. In the radial setting, uniqueness then forces the solution to be the ground state up to phase and scaling, contradicting the initial condition \eqref{eq:threshold-ass}.

We prove that finite mass global forward solutions satisfying \eqref{eq:threshold-ass} converges exponentially, modulo phase and scaling, to the ground state. 

\begin{proposition}\label{prop:convergence-above-detailed}
Let $u$ be a radial global forward solution to \eqref{BNLS} satisfying \eqref{eq:threshold-ass} and additionally $u_0\in L^2({\mathbb{R}^6})$.
Then there exist $\theta_\infty\in\mathbb{R}/(2\pi\mathbb{Z})$, $\lambda_\infty>0$, and constant
$c>0$ such that
\begin{equation}\label{convergence-above-detailed}
 \left\|u(t)-e^{-i\theta_\infty}\lambda_\infty Q(\lambda_\infty\cdot)\right\|_{\dot H^2}
 \lesssim e^{-ct},\qquad\text{for all }t\geq0.
\end{equation}
\end{proposition}

The proof combines a localized virial argument with the modulation estimates obtained in Proposition \ref{P:ConstructMod}. To this end, recall the functional $V_R(t)$ defined in \eqref{VR-definition-detailed}.


\begin{lemma}[Localized virial estimates]\label{lem:localized-virial-above}
Let $u$ be a radial solution to \eqref{BNLS} satisfying \eqref{eq:threshold-ass} and $u_0\in L^2({\mathbb{R}^6})$. There exist $\delta_1>0$, $R_0>0$, such that, for every $R\geq R_0$, we have
\begin{equation}\label{eq:lemma-VR-bound}
 |V_R(t)|\lesssim R^4 d(t).
\end{equation}
Moreover, for $R\geq R_0$ sufficiently large, we also have
\begin{equation}\label{eq:lemma-VR-derivative}
 V_R'(t)\leq -16 d(t),\qquad t\geq0.
\end{equation}
\end{lemma}

\begin{proof}

Estimate \eqref{eq:lemma-VR-bound} is given by Lemma~\ref{L:VRbound}.

Next, we turn to the proof of estimate \eqref{eq:lemma-VR-derivative}. By \eqref{eq:virialthreshold} and \eqref{eq:defd},
\begin{equation}\label{eq:viriald}
 V_R'(t)=-32d(t)+\mathcal E_R(u(t)).
\end{equation}
Again, we estimate the error in the same two regimes: away from and close to the ground-state orbit. Fix $0<\delta_1<\delta_0$, with $\delta_0$ as in Proposition \ref{P:ConstructMod}.

Suppose first that $d(t)\geq\delta_1$. Since $\varphi''\leq2$ and $\varphi'/r\leq2$ we have
\begin{equation}\label{eq:E12neg}
 E^1_R(u)\leq0.
\end{equation}
Since $|\partial_r^2\Delta\varphi_R|+|\Delta^2\varphi_R|\lesssim R^{-2}$ and $|\Delta^3\varphi_R|\lesssim R^{-4}$, mass conservation gives
\begin{equation}\label{eq:E3away}
 |E^2_R(u)|\lesssim R^{-2}\norm{\nabla u}{2}^2+R^{-4}\norm{u_0}{2}^2.
\end{equation}
For the nonlinear term $E^3_R(u)$, we observe that ($12-\Delta\varphi_R$) is supported in $|x|>R$. From the radial biharmonic Sobolev estimate (see, for instance, Boulenger and Lenzmann \cite[(2.1)]{BL17})
\begin{equation}\label{eq:radialsob}
 |u(x)|\lesssim |x|^{-5/2}\norm{u}{2}^{3/4}\normp{u}^{1/4}
\end{equation}
we have
\begin{equation}\label{eq:E6away1}
 |E^3_R(u)|\lesssim \int_{|x|>R}|u|^6d x
 \lesssim R^{-10}\norm{u_0}{2}^5\normp{ u}\lesssim R^{-10} \left(\norm{u_0}{2}^{10}+\normp{u}^2\right).
\end{equation}
Moreover, interpolation inequality and mass conservation yield
\begin{equation}\label{eq:gradinterpolation}
 \norm{\nabla u}{2}^2\leq\norm{u_0}{2}\normp{u}
 \lesssim \norm{u_0}{2}^2+\normp{u}^2
 \lesssim \norm{u_0}{2}^2+\normp{Q}^2+d(t).
\end{equation}
Since $d(t)\geq\delta_1$, every constant term can be absorbed into a multiple of $d(t)$. For $R\geq1$, collecting the estimates for $E^1_R(u)$, $E^2_R(u)$ and $E^3_R(u)$, we deduce
\begin{equation}\label{eq:erroraway}
 \mathcal E_R(u(t))\leq C(u_0,Q,\delta_1)R^{-2}d(t).
\end{equation}
Consequently, after taking $R$ sufficiently large,
\begin{equation}\label{eq:Vprimeaway}
 V_R'(t)\leq-16d(t),
\end{equation}
away from the ground state.

Next, assume $d(t)<\delta_1$, so that the modulation decomposition \eqref{E:solutiondecom} is available. It remains to ensure that $\lambda(t)R\geq 1$ uniformly throughout the modulation region. This is where the finite-mass assumption plays a role. By the conservation of mass
\begin{align*}
 \lambda(t)^2\norm{u_0}{2}
 &=\norm{Q+v}{2}
 \geq\norm{Q+v}{L^2(|x|\leq 1)}\\
 &\geq\norm Q{L^2(|x|\leq 1)}-\norm v{L^2(|x|\leq 1)}
\end{align*}
The critical Sobolev embedding yields
\[
 \norm v{L^2(B_1)}\lesssim\norm v6\lesssim\norm{\Delta v}{2}\lesssim d(t).
\]
After decreasing $\delta_1$ if needed, there exists $c_0>0$ such that 
\begin{equation}\label{eq:lowerlambda}
\lambda(t)\geq c_0>0, \quad \mbox{whenever}\quad d(t)<\delta_1.
\end{equation}
Fix $R\geq c_0^{-1}$, so $\lambda R\geq1$ throughout the modulation region. From Lemma~\ref{L:errornear}, we deduce
\[
\abs{\mathcal E_R(u(t))}\leq C\left(\frac1{c_0R}+\delta_1\right)d(t).
\]
Taking first $\delta_1$ small and then $R$ large, we obtain \eqref{eq:Vprimeaway} also in the modulation region, concluding the proof of \eqref{eq:lemma-VR-derivative}.
\end{proof}

We now prove Proposition \ref{prop:convergence-above-detailed}. The argument in the biharmonic setting is substantially more delicate than its counterpart for the classical nonlinear Schrödinger equation. In the latter case, the virial functional \eqref{VR-definition-detailed} is obtained as the time derivative of a localized mass functional, which is nonnegative. This allows one to deduce the positivity of the virial functional \eqref{VR-definition-detailed}. In the biharmonic setting, however, this relation is no longer available. We are therefore led to an ODE argument, as in \cite[Theorem 1.1]{SH26}, where the finite-mass assumption again plays an essential role. Moreover, to ensure that the solution remains in the modulation region for all sufficiently large times, we need careful control of all the modulation parameters. 

\begin{proof}[Proof of Proposition \ref{prop:convergence-above-detailed}]

We assume that $\delta_1>0$ and $R>R_0$ are chosen so that the estimates \eqref{eq:lemma-VR-bound} and \eqref{eq:lemma-VR-derivative} in Lemma \ref{lem:localized-virial-above} hold.

\textbf{Step 1. Positivity of $V_R$ and integrability of $d$.}

We first claim that $V_R(t)>0$ for all $t\geq0$. Otherwise, we may assume, without loss of generality, that there exists $t_0>0$ such that
\begin{equation}\label{eq:negV_R}
V_R(t)<0, \quad \mbox{for all}\quad t\geq t_0. 
\end{equation}
Indeed, if there exists $t_1\geq0$ such that $V_R(t_1)=0$, then, by \eqref{eq:lemma-VR-derivative}, $V_R(t)\leq V_R(t_0)<V_R(t_1)=0$, for all $t\geq t_0>t_1$.

We now show that condition \eqref{eq:negV_R} implies that the solution leaves the modulation region for all sufficiently large times. From estimates \eqref{eq:lemma-VR-bound} and \eqref{eq:lemma-VR-derivative} we have
\[
-V_R'(t)\gtrsim d(t)\gtrsim |V_R(t)|=-V_R(t), \quad \mbox{for all}\quad t\geq t_0.
\]
Gr\"onwall's inequality, combined with \eqref{eq:lemma-VR-bound} and \eqref{eq:negV_R}, yields
\begin{equation}\label{eq:dexp-lower}
 d(t)\gtrsim -V_R(t) \gtrsim {-V_R(t_0)} e^{c(t-t_0)}=|V_R(t_0)| e^{c(t-t_0)},\quad \mbox{for all}\quad t\geq t_0.
\end{equation}

We next show that the estimates \eqref{eq:negV_R} and \eqref{eq:dexp-lower} are incompatible with forward global existence in the finite-mass setting. By \eqref{eq:dexp-lower}, there exists $t_1\geq t_0$ such that $d(t)\geq\delta_1$ for all $t\geq t_1$, so that the solution remains outside the modulation neighborhood. First, by the interpolation estimate $\norm{\nabla u}{2}\leq\norm u2^{1/2}\normp{u}^{1/2}$ and mass conservation, we obtain
\begin{equation}\label{eq:VRmass}
 |V_R(t)|\lesssim R\norm{u(t)}2\norm{\nabla u(t)}2
 \lesssim R\norm{u_0}{2}^{3/2}\normp{u(t)}^{1/2} \lesssim R\norm{u_0}{2}^{3/2}d(t)^{1/4},
\end{equation}
where the third inequality follows from $\normp{u(t)}^2=\normp{Q}^2+d(t)\lesssim_{\delta_1}d(t)$, for all $t\geq t_1$. Combining \eqref{eq:lemma-VR-derivative} and \eqref{eq:negV_R} with the estimate above, we have
\[
 -V'_R(t)\gtrsim d(t)\gtrsim (-V_R(t))^4, \quad \mbox{for all} \quad t\geq t_1.
\]
Therefore, the quantity $-V_R(t)$ satisfies a differential inequality that implies finite-time blow-up, contradicting forward global existence (see \cite[Theorem 1]{BL17} and \cite[Theorem 1.1]{SH26} for further details).

We have proved that $V_R$ is positive. Thus, from estimates \eqref{eq:lemma-VR-bound} and \eqref{eq:lemma-VR-derivative}, we obtain 
\[
\int_t^T d(s)ds \lesssim V_R(t)-V_R(T)\leq V_R(t)\lesssim d(t), \quad \mbox{for all} \quad T>t.
\]
Letting $T\to\infty$ and using Gr\"onwall's inequality, we deduce
\begin{equation}\label{eq:Dexp}
\int_t^\infty d(s)d s\lesssim e^{-c t}.
\end{equation}

In particular, for every large integer $n$, there exists a point $s_n\in[n,n+1]$ such that
\begin{equation}\label{eq:snchoice}
d(s_n)\leq\int_n^{n+1}d(s)d s\lesssim e^{-cn}.
\end{equation}
Thus $s_n \sim n$ and the modulation decomposition is available at $s_n$ for all sufficiently large $n$.

\textbf{Step 2. Localized mass and a polynomial upper bound for $\lambda(s_n)$.}

We first establish a localized mass transport estimate. Choose a smooth radial function, satisfying $0\leq\chi\leq1$, $\chi(x)=1$ for $|x|\leq 1$ and vanishing for $|x|\geq 2$. Let $\chi_R(x)=\chi(x/R)$ and define
\[
 M_R(t)=\int \chi_R(x)|u(t,x)|^2d x.
\]
Differentiating in time and using the equation \eqref{BNLS} we have
\begin{equation}\label{eq:Mderivative}
 M_R'(t)=2\operatorname{Im}\int_{\R^6}
 \Delta u\left((\Delta\chi_R)\overline u+2\nabla\chi_R\cdot\nabla\overline u\right)d x.
\end{equation}
Therefore, by the interpolation estimate $\norm{\nabla u(t)}2
 \leq\norm{u_0}2^{1/2}\normp{u(t)}^{1/2}$, Young's inequality, mass conservation and relation \eqref{eq:defd}, we obtain, for $R\geq1$,
 \begin{align*}\label{eq:Mderivativebound1}
 |M_R'(t)|
 &\lesssim R^{-2}\normp{u(t)}\norm{u_0}2
 +R^{-1}\normp{u(t)}\norm{\nabla u(t)}2\\
 &\lesssim R^{-1}(\norm{u_0}2+\norm{u_0}2^{1/2})\normp{u(t)}^2\\
 &\lesssim R^{-1}(1+d(t)).
\end{align*}
Integrating the above estimate from $0$ to $t$ and using \eqref{eq:Dexp} yields
\begin{equation}\label{eq:massslowtransport}
\quad |M_R(t)-M_R(0)|\lesssim \frac{1+t}{R},\quad\mbox{for all}\quad R\geq1.
\end{equation}

At time $s_n$, set $d(s_n):=d_n$, $\lambda(s_n):=\lambda_n$, $\theta(s_n):=\theta_n$ and $v(s_n):=v_n$. We then write
\begin{equation}\label{eq:snmod}
 u(s_n,x)=e^{-i\theta_n}\lambda_n w_n(\lambda_nx) \quad \mbox{and} \quad
 w_n=Q+v_n,
\end{equation}
Since we have the lower bound \eqref{eq:lowerlambda} in the modulation region, we can choose $R_n= n^2$ and restrict to $n$ large enough such that $n^2\lambda_n\geq 1$. Therefore
\begin{align}
 \int_{|x|\leq n^2}|u(s_n,x)|^2d x
  & =\lambda_n^{-4}\int_{|y|\leq n^2\lambda_n}|w_n(y)|^2d y\notag\\
 &\lesssim \lambda_n^{-4}
 \left(\norm Q{L^2(|x|\leq n^2\lambda_n)}^2+\norm{v_n}{L^2(|x|\leq n^2\lambda_n)}^2\right)\notag\\
 &\lesssim \frac{n^4}{\lambda_n^2}+n^8d_n^2,
 \label{eq:massuppermod}
\end{align}
where in the last line we have used $Q(x)\lesssim(1+|x|)^{-2}$ and $\norm{v_n}{L^2(|x|\leq\lambda_nR)}\lesssim (\lambda_nR)^2\norm{v_n/|x|^2}{L^2}\lesssim (\lambda_nR)^2 d_n$, with $R=n^2$, by the second-order Hardy inequality and the modulation estimate for $v_n$ in \eqref{ModEstm}.

Now, since $\chi_{n^2}$ is supported in $B_{2n^2}$,  estimate \eqref{eq:massuppermod}, with $2n^2$ in place of $n^2$, and  \eqref{eq:massslowtransport} imply
\begin{equation}\label{eq:masslowerRn}
 M_{n^2}(0)-C\frac{1+s_n}{n^2}\leq M_{n^2}(s_n) \lesssim \frac{n^4}{\lambda_n^2}+n^8d_n^2.
\end{equation}
Note that $M_{n^2}(0)\to\norm{u_0}2^2$, $(1+s_n)/n^2\to0$ and $n^8d_n^2 \lesssim n^8 e^{-2cn}\to0$ by \eqref{eq:snchoice}. Hence,
\begin{equation}\label{eq:polylambda}
\lambda_n\lesssim n^2,
\end{equation}
in particular, $\lambda_n$ grows at most polynomially in $n$.

\textbf{Step 3. Modulation region and uniform bounds for the scaling parameter.}

Fix a number $0<\delta_*<\delta_1$ so that all modulation estimates \eqref{ModEstm} hold for $d(t)<\delta_*$. For large $n$, $d_n=d(s_n)<\delta_*/2$ by \eqref{eq:snchoice}. Define the maximal forward modulation interval
\begin{equation}\label{eq:Tndef}
 T_n:=\sup\left\{T>s_n:\ d(t)<\delta_*\text{ for every }t\in[s_n,T)\right\}.
\end{equation}
On $[s_n,T_n)$ the scale parameter is well defined and \eqref{ModEstm} implies, for every $t\in[s_n,T_n)$, that
\begin{equation}\label{eq:lambdainv4difference}
 |\lambda(t)^{-4}-\lambda_n^{-4}|
 \lesssim\int_{s_n}^{t} \abs{\frac{d}{d t}\lambda(t)^{-4}}
 \lesssim\int_{s_n}^{t}d(s)d s
 \lesssim e^{- cn}.
\end{equation}
The polynomial bound \eqref{eq:polylambda} implies $\lambda_n^{4}e^{-c n}
 \lesssim n^8e^{-c n}\to 0$, which implies, after increasing $n$ if necessary, that
\begin{equation}\label{eq:lambdacomparable}
 \frac12\lambda_n^{-4}\leq\lambda(t)^{-4}\leq\frac32\lambda_n^{-4}, \quad \mbox{for all} \quad t\in[s_n,T_n).
\end{equation}

We now control the modulation parameter $\alpha(t)$. By \eqref{ModEstm} and \eqref{eq:lambdacomparable}, for every $t\in[s_n,T_n)$, we have
\begin{align}
 |\alpha(t)-\alpha(s_n)|
 \lesssim\int_{s_n}^{t}|\alpha'(s)|ds
 \lesssim\int_{s_n}^{t}\lambda(s)^4d(s)d s
 \lesssim n^8e^{-c n}.
 \label{eq:alphainterval}
\end{align}
Moreover, by \eqref{ModEstm} and \eqref{eq:snchoice}, we also have $|\alpha(s_n)|\lesssim d(s_n)\lesssim e^{-c n}$, therefore
\begin{equation}\label{eq:alphaintervalsmall}
 \sup_{t\in[s_n,T_n)}|\alpha(t)|\to 0, \quad \mbox{as}\quad n\to\infty.
\end{equation}
If $T_n<\infty$, continuity and the maximality in \eqref{eq:Tndef} imply that there exists a sequence $t_k\uparrow T_n$ such that $d(t_k)\geq \delta_*/2$. On the other hand, for $n$ sufficiently large,  \eqref{eq:alphaintervalsmall} and the comparability $|\alpha(t)|\sim d(t)$ in the modulation region yield a contradiction.

Hence, for a fixed index $n_0$ sufficiently large, $T_{n_0}=+\infty$. Set $T_0=s_{n_0}$, then 
\begin{equation}\label{eq:modreg}
d(t)<\delta_*,\quad \mbox{for every}\quad t\geq T_0
\end{equation}
and relation \eqref{eq:lambdacomparable}, now with the single fixed number $\lambda_{n_0}$, yields
\begin{equation}\label{eq:lambdauniform}
 \lambda(t)\sim 1, \quad\text{for every }t\geq T_0.
\end{equation}

\textbf{Step 4. Exponential convergence of the solution and the parameters.}

Once \eqref{eq:modreg} and \eqref{eq:lambdauniform} are established, we combine \eqref{ModEstm} and \eqref{eq:Dexp}, together with an argument similar to the one used in \eqref{eq:alphainterval}, to obtain, for $\tau>t$,
\begin{equation}\label{eq:modderivboundedscale}
 |\alpha(t)-\alpha(\tau)|+|\theta(t)-\theta(\tau)|+|\lambda(t)-\lambda(\tau)|
 \lesssim \int_t^{\tau}d(s)ds\lesssim e^{-ct}.
\end{equation}
Thus, all these quantities satisfy the Cauchy criterion as $t\to+\infty$ and therefore converge to some limits $\alpha_{\infty}\in \mathbb{R}$, $\theta_\infty\in\mathbb{R}/(2\pi\mathbb{Z})$ and $\lambda_\infty\in (0,+\infty)$. In particular, since $|\alpha(t)|\sim d(t)$ and $d(s_n)\to0$, we have $\alpha_\infty=0$. Therefore, we obtain the exponential decay estimate
$$
d(t)+ |\alpha(t)| + |\theta(t)-\theta_\infty|+|\lambda(t)-\lambda_\infty| \lesssim e^{-ct},
$$
which implies \eqref{convergence-above-detailed}, since $\left\|e^{-i\theta(t)}\lambda(t) v(t,\lambda(t)\cdot)\right\|_{\dot H^2}=\|v(t)\|_{\dot{H}^2}\sim d(t)$, after changing the implicit constant to cover the compact interval $0\leq t\leq T_0$. This concludes the proof of Proposition \ref{prop:convergence-above-detailed}.
\end{proof}

\begin{corollary}\label{cor6}
Let $u$ be a radial solution to \eqref{BNLS} satisfying \eqref{eq:threshold-ass} and assume that $u_0\in L^2(\mathbb R^6)$. Then $u$ cannot be defined for all $t\in\mathbb R$.
\end{corollary}

\begin{proof}
Suppose, by contradiction, that $u$ is a global solution. Since $\overline{u(-t)}$ is a global forward solution, we apply Proposition \ref{prop:convergence-above-detailed} to deduce
$$
\lim_{t\to\pm\infty} d(t)=0.
$$
In particular, by the localized virial estimate \eqref{eq:lemma-VR-bound}, for a fixed sufficiently large $R$, we have
$$
\lim_{t\to\pm\infty}V_R(t)=0.
$$
On the other hand, estimate \eqref{eq:lemma-VR-derivative} implies that $V_R(t)$ is non-increasing and therefore $V_R(t)\equiv 0$. In particular $0=V'_R(0)\leq -16d(0)$, which contradicts \eqref{eq:defd}.
\end{proof}
	
\section{Proof of the main results}
We are finally in a position to prove our main results. 
\begin{proof}[Proof of Theorem \ref{T:Orbits}]

The existence of the solutions $Q^\pm$ is given by Corollary \ref{C:SpecialSolutions}. It remains to prove that $Q^-$ is global and scatters backward in time. Since $E(Q^-)=E(Q)$ and $\|Q^-(0)\|_{\dot{H}^2} < \|Q\|_{\dot{H}^2} $, Proposition \ref{prop7.4} guarantees that $Q^-$ is global. 

Now, if $Q^-$ does not scatter backward in time, Proposition \ref{prop7.4} implies that $Q^-$ is compact modulo scaling in $(-\infty, 0]$. But then, by time reversal symmetry and Proposition \ref{prop:convergence-below-detailed} (c.f. \eqref{E:limitControlDistance}) one would get
\[
\int_{-\infty} ^{+\infty} d(Q^-(s))ds \lesssim \lim_{t \to -\infty} d(Q^-(t)) + \lim_{t \to +\infty} d(Q^-(t)) = 0
\]
which implies $d(Q^-(t)) \equiv 0$, contradicting $\|Q^-(0)\|_{\dot{H}^2} < \|Q\|_{\dot{H}^2} $.
\end{proof}

\begin{proof}[Proof of Theorem \ref{T:Classification}]
The case $\|u_0\|_{\dot{H}^2} < \|Q\|_{\dot{H}^2}$ follows directly from Propositions \ref{prop7.4} and \ref{prop:convergence-below-detailed} and Corollary \ref{C:SpecialSolutions}. The case $\|u_0\|_{\dot{H}^2} = \|Q\|_{\dot{H}^2}$ follows from the variational characterization of $Q$. Finally, if $\|u_0\|_{\dot{H}^2} > \|Q\|_{\dot{H}^2}$ and $u_0 \in L^2(\R^6)$, suppose that $u(t)$ does not blow up in finite time in both time directions. Then, by Proposition \ref{prop:convergence-above-detailed} there exist $\theta_\infty\in\mathbb{R}/(2\pi\mathbb{Z})$, $\lambda_\infty>0$, and constant
$c>0$ such that
\begin{equation}
 \left\|u(t)-e^{-i\theta_\infty}\lambda_\infty Q(\lambda_\infty\cdot)\right\|_{\dot H^2}
 \lesssim e^{-ct},\qquad\text{for all }t\geq0.
\end{equation}
or similarly backward in time. On the other hand, by Corollary \ref{C:SpecialSolutions} this would imply that $u = Q^+$ modulo symmetries of the equation, but $Q^+ \notin L^2(\R^6)$ reaching a contradiction. 

\end{proof}

\textbf{Acknowledgments.} L.C. was partially supported by Conselho Nacional de Desenvolvimento Cient\'ifico e Tecnol\'ogico - CNPq grants 307733/2023-8 and 404800/2024-6 and Funda\c{c}\~ao de Amparo a Pesquisa do Estado de Minas Gerais - FAPEMIG grants APQ-03186-24 and APQ-03752-25. L.G.F. was partially supported by Conselho Nacional de Desenvolvimento Cient\'ifico e Tecnol\'ogico - CNPq grant 307323/2023-4 and Funda\c{c}\~ao de Amparo a Pesquisa do Estado de Minas Gerais - FAPEMIG grant APQ-02211-26. L.C. and L.G.F. were partially supported by Coordena\c{c}\~ao de Aperfei\c{c}oamento de Pessoal de N\'ivel Superior - CAPES grant 88881.974077/2024-01, CAPES/COFECUB grant 88887.879175/2023-00 and Funda\c{c}\~ao de Amparo a Pesquisa do Estado de Minas Gerais - FAPEMIG grant RED-00133-21. M. H. was partially supported by Conselho Nacional de Desenvolvimento Cient\'ifico e Tecnol\'ogico - CNPq grant 152434/2024-0. R.S was partially supported by Conselho Nacional de Desenvolvimento Cient\'ifico e Tecnol\'ogico - CNPq grant 201049/2025-2 and by Funda\c{c}\~ao de Amparo a Pesquisa do Estado de Minas Gerais - FAPEMIG.

\bibliographystyle{plain}
\bibliography{Biblio}
\nocite{*}
	
\end{document}